\documentclass[11pt,letterpaper]{article}
\usepackage[T1]{fontenc}
\usepackage[utf8]{inputenc}
\usepackage[margin=1in]{geometry}
\usepackage{newtxtext,amsmath,amsthm,newtxmath,microtype,booktabs}
\usepackage[authoryear,round,sort]{natbib}
\usepackage{setspace}
\usepackage{graphicx}
\usepackage{tikz}
\usepackage{placeins}
\graphicspath{{figures/}}
\usepackage{xcolor}
\definecolor{DarkRed}{HTML}{8C1515}
\usepackage[
  colorlinks=true,
  linkcolor=DarkRed,
  citecolor=DarkRed,
  urlcolor=DarkRed,
  pdfauthor={Yoann Pull and Aaditya Ramdas},
  pdftitle={Gaffke likelihood ratio test and universal inference}
]{hyperref}
\usepackage[capitalise,noabbrev,nameinlink]{cleveref}
\numberwithin{equation}{section}
\newtheorem{theorem}{Theorem}[section]
\newtheorem*{gaffketheorem}{Theorem}
\newtheorem{proposition}[theorem]{Proposition}

\newtheorem{lemma}[theorem]{Lemma}
\theoremstyle{remark}

\newtheorem{remark}[theorem]{Remark}
\newtheorem{example}[theorem]{Example}
\crefname{example}{example}{examples}
\Crefname{example}{Example}{Examples}
\crefname{projectionremark}{remark}{remarks}
\Crefname{projectionremark}{Remark}{Remarks}
\crefname{remark}{remark}{remarks}
\Crefname{remark}{Remark}{Remarks}
\theoremstyle{plain}
\newcommand{\Pnull}{\mathcal P_0}
\newcommand{\E}{\mathbb E}
\newcommand{\KL}{\mathrm{KL}}
\newcommand{\pG}{p_{\mathrm{GUI}}}
\newcommand{\pSP}{p_{\mathrm{SPUI}}}
\newcommand{\pUI}{p_{\mathrm{SUI}}}
\newcommand{\pSS}{p_{\mathrm{SSUI}}}
\newcommand{\SymPol}{\mathrm{SP}}
\newcommand{\Dir}{\operatorname{Dirichlet}}
\makeatletter
\renewcommand{\@maketitle}{%
  \vspace*{-60pt}%
  \begin{center}
    {\LARGE\@title\par}%
    \ifx\@author\@empty\else
      \vspace{0.65em}{\large\@author\par}%
    \fi
    \ifx\@date\@empty\else\vspace{0.55em}{\normalsize\@date\par}\fi
  \end{center}}
\makeatother
\title{Gaffke likelihood ratio test and universal inference}
\author{%
  \begin{tabular}[t]{@{}c@{\hspace{3.6em}}c@{}}
    Yoann Pull\thanks{This work was completed during the first author's visit
      to the Department of Statistics at~Stanford~University.}
      & Aaditya Ramdas \\[4pt]
    \small University of Orléans (LEO) & \small Department of Statistics \\[-2pt]
    \small Square Research Center & \small Stanford University \\[-1pt]
    \small\href{mailto:yoann.pull.pro@gmail.com}{\color{black}\texttt{yoann.pull.pro@gmail.com}}
      & \small\href{mailto:aramdas@stanford.edu}{\color{black}\texttt{aramdas@stanford.edu}}
  \end{tabular}}
\date{December 21, 2026}

\begin{document}
\maketitle
\begin{abstract}
\noindent
We introduce the Gaffke likelihood ratio test of $P$ against
$Q\ll P$, which combines the individual likelihood ratios
using a $p$-value proposed by Gaffke for testing the mean of
a nonnegative random variable. The Gaffke test is valid over
the half-space of laws $R\ll P$ with $\int(dQ/dP)\,dR\leq1$
and is Bahadur efficient at every mixture of $P$ and $Q$
with finite divergence from $P$. The Neyman--Pearson test,
by contrast, can exceed its nominal level under laws in this
half-space arbitrarily close to $P$ and generally loses
efficiency at interior mixtures.
In universal inference, misspecification
of the alternative arises naturally from estimating it on a
training sample. We propose Gaffke universal inference,
which is at least as powerful as split universal inference
against every alternative when both tests use the same split
and fitted density. At a fixed null density, Gaffke universal
inference can attain the optimal exponential rate even when split universal
inference has rate zero. Computing the Gaffke $p$-value
requires taking a supremum over the null, for which the null
maximum likelihood estimator no longer suffices in general.
We show that this optimization is convex for many parametric
nulls and reduces to a finite-dimensional convex program even
for the class of log-concave densities. For Gaussian mixtures
with unrestricted variances, we bound the supremum by a
finite cover of the parameter space. This allows Gaffke
universal inference to reject without smoothing the likelihood
in problems where split and subsampled universal inference
never reject.
\end{abstract}
\noindent\emph{Some key words:} Bahadur efficiency; E-value;
Likelihood ratio test; Universal inference.

\section{Introduction}\label{sec:intro}

\paragraph{Motivation.}
Suppose we have independent observations and wish to
test a simple null hypothesis $P$ against a simple
alternative $Q$. The Neyman--Pearson test \citep{neyman1933}
multiplies the individual likelihood ratios and calibrates
their product under $P$ to control the type~I error at
level $\alpha$. Among all tests of this level, it is most
powerful against $Q$. This optimality, however, does not
imply robustness to misspecification of either law.
Its type~I error can exceed $\alpha$ under laws arbitrarily
close to $P$. When the observations come from a mixture
$(1-t)P+tQ$, the test designed for $Q$ can be less
powerful than the test designed for the mixture, even
when $t$ is close to one.

For composite hypotheses, determining the null distribution
of the likelihood ratio statistic can itself be challenging,
particularly in irregular models. To address this difficulty,
\citet{wrb} introduced universal inference, which provides
finite-sample validity without regularity conditions.
Their split likelihood ratio test, which we call split
universal inference, fits an alternative density $\hat q$
on a training sample and, for each null density $p$,
multiplies the individual likelihood ratios $\hat q/p$
over an independent holdout. By Markov's inequality, the
inverse of their product, capped at one, is a valid
$p$-value under $p$. Taking the
supremum over the null densities gives a valid $p$-value
for the composite null.

Even when the model is correctly specified, the fitted
density $\hat q$ generally differs from the law generating
the holdout. A single observation to which $\hat q$
assigns little density relative to $p$ can make the
entire product small. A small likelihood ratio can also
arise from a large null density, as when testing the
order of a Gaussian mixture with unrestricted variances.
Under the null of at most $k$ components, with $k\geq2$,
one component can collapse on any held-out observation
\citep{chentanzhang}, making the null likelihood
arbitrarily large and the split e-value zero. Averaging
e-values over repeated splits, as in subsampled universal
inference \citep{wrb,dunn}, can reduce the
conservatism due to sample splitting
\citep{tsedavison,strieder2022}. In this example, however,
every split gives an e-value of zero, so neither split
nor subsampled universal inference can reject. One way
to restore boundedness is to smooth the likelihoods
\citep{seolindsay,wrb}, but the resulting tests have
little power in our simulations.

\paragraph{Gaffke's merger.}
In this paper, we propose to combine the individual
likelihood ratios using a statistic introduced by
\citet{gaffke} for testing the mean of a nonnegative
random variable. For independent observations, the individual
likelihood ratios are themselves independent e-variables
under the null, that is, nonnegative random variables
with means at most one
\citep{vovkwang2021,grunwaldsafe,ramdaswang}.
As \citet{minggaffke} observed, Gaffke's statistic
provides a way to merge such e-values directly into
a $p$-value. To test whether the mean is at most one, Gaffke forms
a weighted sum of the $n$ observations using the first
$n$ of $n+1$ uniform Dirichlet weights. The resulting
$p$-value is the probability, over the weights, that
this sum is at most one. Gaffke conjectured its
finite-sample validity, which \citet{vlassis} recently
established even for independent e-variables with
different distributions.

\paragraph{Contributions.} We introduce the Gaffke likelihood
ratio test of $P$ against $Q$ and show that it is robust to
misspecification of either law. The test is valid over a
half-space of null laws containing $P$ (\Cref{thm:validity}),
whereas the Neyman--Pearson test is calibrated
under $P$ alone and can exceed its level under laws of this
half-space arbitrarily close to $P$. Under every mixture
$Q_t=(1-t)P+tQ$ with $\KL(Q_t\|P)<\infty$, the Gaffke test
attains the optimal Bahadur rate \citep{bahadur1967} without
knowing $t$ (\Cref{thm:segment}). The Neyman--Pearson test
generally loses rate at interior mixtures (\Cref{thm:exact-tail-loss}).

We then use the Gaffke likelihood ratio test in universal
inference, testing each null density against the fitted
density $\hat q$ and taking the supremum of the resulting
$p$-values over the null. We call this procedure Gaffke
universal inference. It is valid in finite samples conditional
on the training sample and, on the same split and with the
same fitted density, rejects whenever split universal
inference does (\Cref{prop:chain}). It can be strictly more
powerful even with only two held-out observations
(\Cref{ex:bernoulli-two}). At a fixed null density $p$,
a fit equal to the density $h$ of the holdout observations would
give both tests the rate $\KL(h\|p)$. With a misfitted $\hat q$,
the rate of split universal inference falls by $\KL(h\|\hat q)$,
down to a minimum of zero. Gaffke universal inference loses only
the divergence from $h$ to the closest mixture of $p$ and $\hat q$
(\Cref{thm:misfit}). For a composite null, we characterize the
rate under a compactness condition and show that, with a
consistent fit, Gaffke universal inference attains the largest
rate of any valid test based on the holdout (\Cref{prop:detection}).

The null maximum likelihood estimator need not attain the
Gaffke supremum. To reject at level $\alpha$, it suffices to
bound the supremum from above by $\alpha$. We obtain such
bounds by maximizing a weighted null log-likelihood, a convex
problem for many parametric nulls (\Cref{prop:comp-concavity}).
For log-concave densities, this problem becomes a finite-dimensional
convex program (\Cref{prop:comp-tent}). For Gaussian mixtures
with unrestricted variances, Gaffke universal inference can
reject even though split universal inference never does
(\Cref{prop:comp-spikes}). A finite cover gives upper bounds
that converge to the Gaffke $p$-value (\Cref{prop:comp-cover}).

In simulations with well-separated Gaussian mixtures, Gaffke
universal inference is substantially more powerful than smoothed
split and subsampled universal inference. When testing log-concavity,
it is faster than subsampled universal inference, more powerful
at moderate separations and less powerful at large ones.

\paragraph{Outline.}
\Cref{sec:gaffke-lrt} studies the Gaffke likelihood ratio
test and \Cref{sec:gaffke-ui} Gaffke universal inference.
\Cref{sec:computing} shows how to compute the Gaffke
$p$-value, and \Cref{sec:simulations} reports the simulations.
\Cref{sec:discussion} concludes. The appendix contains
the proofs and additional numerical results.

\section{The Gaffke likelihood ratio test}\label{sec:gaffke-lrt}

Let $P$ and $Q$ be distinct probability measures on the same measurable space, with $Q\ll P$, and fix a nonnegative, finite version of the likelihood ratio $\ell=dQ/dP$. Under $P^n$, the individual likelihood ratios $E_i=\ell(X_i)$ are independent e-variables, each nonnegative with expectation one \citep{ramdaswang}. The classical likelihood ratio test multiplies them into $\Lambda_n=\prod_{i=1}^n\ell(X_i)$, and its upper-tail $p$-value is
\begin{equation}\label{eq:plr}
 p_{\mathrm{LR},n}(x_{1:n})=P^n\{\Lambda_n(X_{1:n})\ge\Lambda_n(x_{1:n})\}.
\end{equation}
With randomization on the boundary, this gives the most powerful level-$\alpha$ test of $P^n$ against $Q^n$ \citep{neyman1933}. Throughout, \eqref{eq:plr} denotes the unrandomized version.

Gaffke's merger combines the same $n$ numbers differently. For $e\in[0,\infty)^n$, let
\begin{equation}\label{eq:gaffke}
 K_n(e)=\mathbb P_D\Big(\sum_{i=1}^n D_ie_i\le1\Big),\qquad D=(D_0,D_1,\dots,D_n)\sim\Dir(1,\dots,1).
\end{equation}
The probability is over the auxiliary weights only, so $K_n(e)$ is a deterministic function of $e$. Since $D_0$ has coefficient zero, $(D_1,\dots,D_n)$ is uniform on the simplex $\{u\ge0:\sum_iu_i\le1\}$, and $K_n(e)$ is the proportion of this simplex on which $\sum_ie_iu_i\le1$. \citet{gaffke} proposed this statistic for a one-sided hypothesis on the mean of a nonnegative variable and conjectured its validity, which \citet{vlassis} proved. Following \citet{minggaffke}, who interpreted this result as a merger of independent e-values into a $p$-value, we state it in the language of e-variables.

\begin{gaffketheorem}[\citealp{vlassis}]
If $E_1,\dots,E_n$ are independent e-variables, then $\mathbb P\{K_n(E_1,\dots,E_n)\le\alpha\}\le\alpha$ for every $\alpha\in[0,1]$.
\end{gaffketheorem}

The Gaffke likelihood ratio test rejects $P$ when
\begin{equation}\label{eq:pg}
 p_{\mathrm G,n}=K_n\big(\ell(X_1),\dots,\ell(X_n)\big)
\end{equation}
is at most $\alpha$, and it is valid under $P^n$ by the theorem. At $Q^n$, its power is at most that of the Neyman--Pearson test. Its interest lies in what happens when the data come from neither $P$ nor $Q$ exactly. \Cref{sec:lrt-validity} identifies the null laws under which it remains valid, and \Cref{sec:lrt-power} the alternatives under which it attains the optimal exponential rate.

\subsection{Validity over a half-space of null laws}\label{sec:lrt-validity}

The theorem of \citet{vlassis} only requires the ratios to be
independent and each to have expectation at most one. The
latter condition holds under every law in the half-space
\begin{equation}\label{eq:halfspace}
 \mathcal H_\ell=\{R\ll P:\E_R\ell\le1\},
\end{equation}
which contains $P$. Since each $R\in\mathcal H_\ell$
is dominated by $P$, membership does not depend on
the version of $\ell$.

\begin{theorem}[Validity and maximality]\label[theorem]{thm:validity}
If $X_1,\dots,X_n$ are independent with $X_i\sim R_i$ and $R_i\in \mathcal H_\ell$ for each $i$, then $\mathbb P(p_{\mathrm G,n}\le\alpha)\le\alpha$ for every $n$ and $\alpha\in[0,1]$. Conversely, if $X_1,X_2,\dots$ are independent and identically distributed from $R\ll P$ with $\E_R\ell>1$, then $p_{\mathrm G,n}\to0$ almost surely.
\end{theorem}

The first part follows from the theorem of
\citet{vlassis} and the converse from the consistency
result of \citet{gaffke}. We give a proof in
\Cref{app:validity}. The converse shows that
$\mathcal H_\ell$ is the largest class of i.i.d.\
laws dominated by $P$ under which the test is valid
at every sample size. The Neyman--Pearson test,
however, is calibrated under $P^n$ and does not
share this guarantee, even under laws of
$\mathcal H_\ell$ arbitrarily close to $P$.

\begin{example}[Failure of the classical likelihood ratio test]\label[example]{ex:null-calibration}
On $\{a,b,c\}$, take $P=(0.70,0.20,0.10)$ and $Q=(0,0.20,0.80)$, so that $\ell=(0,1,8)$ and $\mathcal H_\ell=\{R:R(a)\ge7R(c)\}$. With two observations, the classical test rejects at level $0.05$ on $\{\Lambda_2\ge8\}=\{(b,c),(c,b),(c,c)\}$, which has probability exactly $0.05$ under $P^2$. Replace each observation independently by $b$ with probability $\varepsilon$. The resulting law $R_\varepsilon=(1-\varepsilon)P+\varepsilon\delta_b$ satisfies $\E_{R_\varepsilon}\ell=1$, so it lies on the boundary of $\mathcal H_\ell$, yet the rejection probability of the classical test is
\[
 2R_\varepsilon(b)R_\varepsilon(c)+R_\varepsilon(c)^2=0.05+0.10\varepsilon-0.15\varepsilon^2,
\]
which exceeds $0.05$ for $0<\varepsilon<2/3$. At the same level, the Gaffke test rejects only on $(c,c)$, since $K_2(8,8)=1/64$, $K_2(1,8)=1/8$, and $K_2$ is nonincreasing in each argument. Its rejection probability is $0.01(1-\varepsilon)^2$. At the design alternative $Q^2$, the powers of the classical and Gaffke tests are $0.96$ and $0.64$.
\end{example}

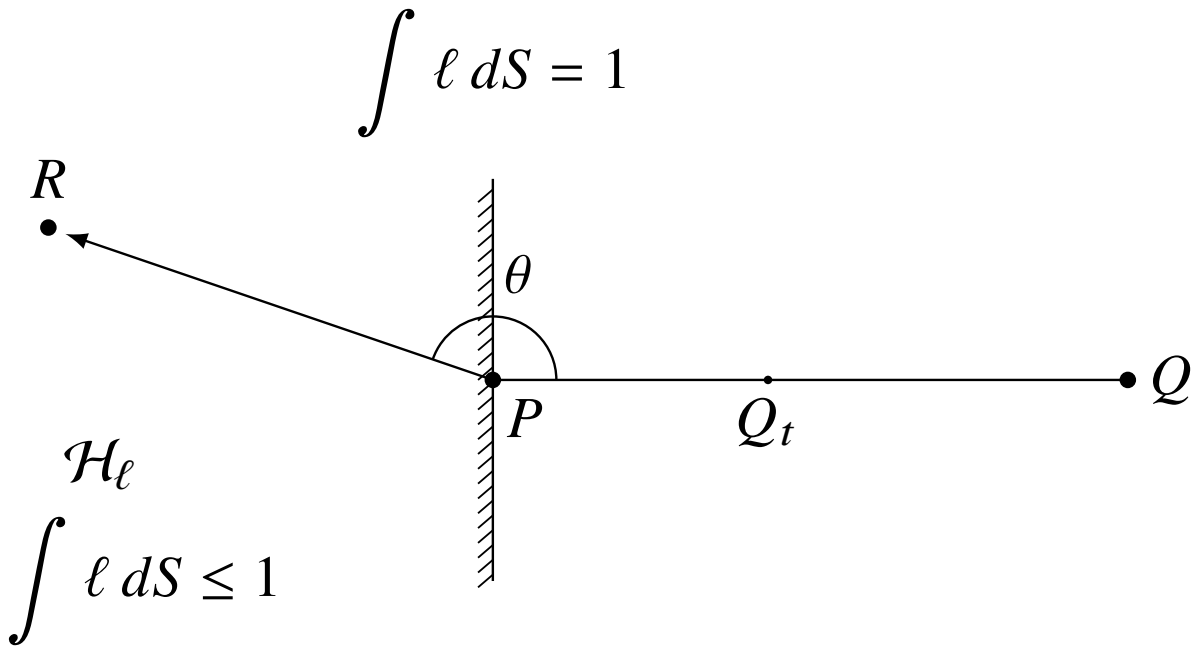
\begin{figure}[!ht]
\centering
\begin{tikzpicture}[x=1.4cm,y=1.4cm,
  dot/.style={circle,fill,inner sep=1.1pt},
  lab/.style={inner sep=2pt}]
  \draw[line width=.45pt] (0,-.95) -- (0,.95);
  \foreach \y in {-.92,-.85,...,.93} \draw[line width=.35pt] (0,\y) -- (-.07,\y-.06);
  \node[lab] at (0,1.45) {$\displaystyle\int\ell\,dS=1$};
  \draw[line width=.45pt] (0,0) -- (3,0);
  \node[dot] at (0,0) {};
  \node[dot] at (3,0) {};
  \fill (1.3,0) circle[radius=.8pt];
  \node[lab] at (.15,-.18) {$P$};
  \node[lab] at (1.3,-.2) {$Q_t$};
  \node[lab,right] at (3.05,0) {$Q$};
  \node[dot] at (-2.1,.72) {};
  \draw[-{latex},line width=.45pt] (0,0) -- (-2.02,.69);
  \node[lab] at (-2.1,.95) {$R$};
  \draw[line width=.45pt] (.3,0) arc[start angle=0,end angle=161,radius=.3];
  \node[lab] at (.12,.5) {$\theta$};
  \node[lab] at (-1.85,-.4) {$\mathcal H_\ell$};
  \node[lab] at (-1.65,-.95) {$\displaystyle\int\ell\,dS\le1$};
\end{tikzpicture}%
\caption{The Gaffke test is valid over $\mathcal H_\ell$ and Bahadur efficient along the segment from $P$ to $Q$ whenever $\KL(Q_t\|P)<\infty$. The hatching marks the side on which $\E_R\ell\leq1$, where $\ell=dQ/dP$. For $R\ne P$, this is equivalent in $L^2(P)$ to $\theta\geq90^\circ$.}
\label{fig:halfspace}
\end{figure}

There are two ways to see the geometry of $\mathcal H_\ell$. When $\KL(Q\|P)<\infty$, a law $R\ll P$ belongs to it exactly when moving from $P$ toward $R$ never decreases the divergence from $Q$ (\Cref{prop:halfspace}). With $r=dR/dP$, the identity $\E_R\ell-1=\E_P\{(r-1)(\ell-1)\}$ expresses the same condition in $L^2(P)$. When both densities are square integrable, its right side is the inner product between the displacements from $P$ to $R$ and from $P$ to $Q$, so $R\ne P$ belongs to $\mathcal H_\ell$ exactly when the angle at $P$ between the directions of $R$ and $Q$ is at least $90^\circ$. The boundary of $\mathcal H_\ell$ is therefore a hyperplane through $P$, and $\mathcal H_\ell$ is the side that faces away from $Q$ (\Cref{fig:halfspace}).

\begin{remark}[Reverse information projection]
When $\KL(Q\|P)<\infty$, $P$ minimizes $\KL(Q\|R)$ over
$R\in \mathcal H_\ell$ and is therefore a reverse information projection of
$Q$ onto $\mathcal H_\ell$ \citep{larsson}.
\end{remark}

\subsection{Efficiency over the segment of alternatives}\label{sec:lrt-power}
For $0\le t\le1$, let $Q_t=(1-t)P+tQ$ be the laws on the segment from $P$ to $Q$. Under $Q_t$, each observation comes from $Q$ with probability $t$ and from $P$ otherwise. Its likelihood ratio is $\ell_t=dQ_t/dP=1-t+t\ell$, and an oracle who knows $t$ can use $\Lambda_{n,t}=\prod_{i=1}^n\ell_t(X_i)$. For independent observations from a law $S$, the Bahadur rate of a sequence of $p$-values $p_n$ is the almost sure limit of $-n^{-1}\log p_n$ \citep{bahadur1967}. A positive finite rate $c$ means that $p_n$ behaves like $e^{-nc}$, so that about $\log(1/\alpha)/c$ observations are needed to reach level $\alpha$. No valid sequence under $P^n$ has a larger rate than $\KL(S\|P)$, and a sequence that attains this bound is Bahadur efficient at $S$.

A bound of \citet{gaffke} (see \Cref{lem:product-bound})
gives
$p_{\mathrm G,n}\leq 1/\max_{0\leq t\leq1}\Lambda_{n,t}$.
This allows the Gaffke test to attain the oracle's
Bahadur rate without knowing $t$.

\begin{theorem}[Bahadur efficiency on the segment]\label[theorem]{thm:segment}
Fix $0\le t\le1$ with $\KL(Q_t\|P)<\infty$. If $X_1,X_2,\dots$ are independent and identically distributed from $Q_t$, then almost surely
\[
 -n^{-1}\log p_{\mathrm G,n}\longrightarrow\KL(Q_t\|P)=\inf_{R\in \mathcal H_\ell}\KL(Q_t\|R).
\]
For any sequence of $p$-values $U_n$ valid under $P^n$, $\limsup_n\,-n^{-1}\log U_n\le\KL(Q_t\|P)$ almost surely.
\end{theorem}

The infimum shows that the information bound for the enlarged null $\mathcal H_\ell$ coincides with the bound for $P$, so the validity of \Cref{sec:lrt-validity} costs no rate. The proof is in \Cref{app:efficiency}. When the segment from $P$ to $Q$ can be extended beyond $Q$,
\Cref{app:beyond} gives the rate on this extension and shows
how to recover efficiency using its far endpoint as the
alternative.

The oracle likelihood ratio test of $P$ against $Q_t$ attains the same rate, since by Markov's inequality its upper-tail $p$-value under $P^n$ is at most $1/\Lambda_{n,t}$ and the converse in \Cref{thm:segment} applies. So does the test that maximizes $\Lambda_{n,t}$ over $t\in[0,1]$, and \Cref{lem:product-bound} even makes $1/\max_t\Lambda_{n,t}$ a valid $p$-value over $\mathcal H_\ell$.

The classical test fixes $t=1$, and it generally loses rate at interior mixtures. Its $p$-value depends on the data only through $\Lambda_n$, which orders the samples optimally along a different family joining $P$ to $Q$. Suppose both $\KL(P\|Q)$ and $\KL(Q\|P)$ are finite, and for $0\le\lambda\le1$ let
\[
 \psi(\lambda)=\log\E_P\ell^\lambda,\qquad \frac{dP_\lambda}{dP}=\ell^\lambda e^{-\psi(\lambda)}.
\]
The likelihood ratio of $P_\lambda^n$ against $P^n$ is $e^{-n\psi(\lambda)}\Lambda_n^\lambda$, which is increasing in $\Lambda_n$ for every $\lambda>0$, so the classical test is most powerful against every $P_\lambda$. Under a mixture $Q_t$, its rate is determined by the member of this family whose mean log likelihood ratio matches that of $Q_t$.

\begin{theorem}[Rate loss of the classical test]\label[theorem]{thm:exact-tail-loss}
Suppose $P\ne Q$ and both $\KL(P\|Q)$ and $\KL(Q\|P)$ are finite. For each $0<t<1$, there is a unique $\lambda_t\in(0,1)$ such that $\E_{P_{\lambda_t}}\log\ell=\E_{Q_t}\log\ell$. If $X_1,X_2,\dots$ are independent and identically distributed from $Q_t$, then almost surely
\[
 -n^{-1}\log p_{\mathrm{LR},n}\longrightarrow\KL(P_{\lambda_t}\|P)=\KL(Q_t\|P)-\KL(Q_t\|P_{\lambda_t}).
\]
If the $P$-essential range of $\ell$ has at least three points, the loss $\KL(Q_t\|P_{\lambda_t})$ is strictly positive for every $0<t<1$. If $\ell$ takes only two values, the classical test and the oracle test of $P$ against $Q_t$ have the same rejection ordering and the same upper-tail $p$-values for every $n$ and $0<t\le1$.
\end{theorem}

The proof is in \Cref{app:efficiency}. For finite sample spaces,
\citet{boroumand2022} obtain the corresponding
fixed-threshold error exponent in their study of mismatched
likelihood ratio tests.

Both families join $P$ to $Q$. A mixture $Q_t$ adds the signal to a random fraction $t$ of the observations, whereas $P_\lambda$ tilts every observation partway toward $Q$. The classical test is most powerful against each $P_\lambda$, whereas the Gaffke test is Bahadur efficient at each $Q_t$. When $\ell$ can vanish, the classical test can lose its entire rate at interior mixtures.

\begin{example}[A likelihood ratio that can vanish]\label[example]{ex:coin}
Suppose we test whether a coin lands heads with probability
$\pi\in(0,1)$ against the alternative that it always lands
heads, so $P=\mathrm{Bern}(\pi)$ and $Q=\delta_1$.
Each head has ratio $1/\pi$ and each tail has ratio zero, so $\KL(P\|Q)=\infty$ and \Cref{thm:exact-tail-loss} does not apply. Under every interior mixture $Q_t=\mathrm{Bern}\{\pi+t(1-\pi)\}$, a tail occurs eventually almost surely, after which $\Lambda_n=0$ and $p_{\mathrm{LR},n}=1$, so the classical test has rate zero. With $k\geq1$ heads in $n$ tosses, the Dirichlet weights of the heads
sum to a $\mathrm{Beta}(k,n+1-k)$ variable, so
\[
 p_{\mathrm G,n}=\mathbb P\{\mathrm{Beta}(k,n+1-k)\le\pi\}=\mathbb P\{\mathrm{Bin}(n,\pi)\ge k\}.
\]
With no heads, $p_{\mathrm G,n}=1$. Thus Gaffke's test coincides
with the exact binomial test and attains the rate $\KL(Q_t\|P)$
by \Cref{thm:segment}. For nine heads in ten tosses and $\pi=1/2$, it gives $11/1024$.
\end{example}

\section{Gaffke universal inference}\label{sec:gaffke-ui}

Universal inference \citep{wrb} uses a split likelihood ratio test, which we call split universal inference, for a composite null $\Pnull$, dividing an i.i.d. sample into a training sample $\mathcal T$ and a holdout $X_1,\dots,X_n$ of $n$ observations, independent of $\mathcal T$. From here on, we identify the laws $P$ and $Q$ of a single observation with their respective densities $p$ and $q$ relative to a common reference measure. We use $\mathcal T$ to fit a density $\hat q$ and
condition on the training sample unless otherwise stated.
For each $p\in\Pnull$, let
\[
 e_i(p)=\hat q(X_i)/p(X_i),\qquad i=1,\dots,n,\qquad
 e(p)=(e_1(p),\dots,e_n(p)).
\]
We take $0/0=0$, $a/0=\infty$ for $a>0$ and $a/\infty=0$
for finite $a\geq0$. We take a product of the ratios $\hat q/p$
to be zero if any factor is zero, even if another is infinite.
Under $P$, the ratios are independent
e-variables, so their product has expectation at most one.
Markov's inequality gives the $p$-value
$\pUI(p)=\min\{1,1/\prod_i e_i(p)\}$.
Taking the supremum over $\Pnull$ yields
\begin{equation}\label{eq:pui}
 \pUI=\sup_{p\in\Pnull}\pUI(p)=\min\Big\{1,\ \sup_{p\in\Pnull}\prod_{i=1}^n\frac{p(X_i)}{\hat q(X_i)}\Big\}.
\end{equation}
If the fitted likelihood vanishes on the holdout, we set
$\pUI(p)=1$ for every $p$ and hence $\pUI=1$.
Any null maximum likelihood estimator based on the holdout
attains the supremum, provided such an estimator exists.

\subsection{Validity and domination}\label{sec:validity-domination}

For each fixed $p\in\Pnull$, applying Gaffke's merger to the holdout ratios gives the valid $p$-value $\pG(p)=K_n(e(p))$ for testing $p$ against $\hat q$. The symmetric-polynomial (SymPol) merger of
\citet{mingsympol} gives a $p$-value between $\pG(p)$
and $\pUI(p)$ \citep{minggaffke}. It combines the same likelihood ratios using the subset means studied by \citet{vovkwang2021}. For $k=1,\dots,n$, let $A_k(e)$ be the mean of all products of $k$ distinct entries of $e$, and set $A_0(e)=1$. Taking the reciprocal of the largest of these means gives the SymPol $p$-value
\[
 \pSP(p)=\SymPol_n(e(p))=\big\{\max_{0\le k\le n}A_k(e(p))\big\}^{-1}.
\]
If any ratio is infinite, we set $\pG(p)=\pSP(p)=0$.
Conditional on the training sample, the held-out ratios are independent e-variables under $p$, so $\pSP(p)$ is also a valid $p$-value for testing $p$ against $\hat q$. More generally, SymPol is valid for co-valid e-variables \citep{mingsympol}.

Taking the supremum over the candidate null densities gives the Gaffke and SymPol universal inference $p$-values,
\begin{equation}\label{eq:profiles}
 \pG=\sup_{p\in\Pnull}\pG(p),
 \qquad
 \pSP=\sup_{p\in\Pnull}\pSP(p).
\end{equation}

The following theorem shows that the Gaffke and SymPol $p$-values are
valid and compares them with the $p$-value of split universal inference on a common split.

\begin{theorem}[Validity and uniform improvement]\label[theorem]{prop:chain}
For every $P\in\Pnull$ and every $\alpha\in(0,1)$, almost surely,
\[
 P(\pG\le\alpha\mid\mathcal T)\le\alpha,
 \qquad
 P(\pSP\le\alpha\mid\mathcal T)\le\alpha.
\]
For every dataset evaluated with the same split and fitted density $\hat q$,
\[
 \pG\le\pSP\le\pUI.
\]
Consequently, SymPol and Gaffke reject whenever split universal inference does. Inverting these tests for the same parameter hypotheses at
level $\alpha$ gives nested confidence sets,
$C_{\mathrm{GUI}}\subseteq C_{\mathrm{SPUI}}\subseteq C_{\mathrm{SUI}}$.
\end{theorem}

The proof in Appendix~\ref{app:chain} relies on the pointwise bound $K_n(e)A_k(e)\leq1$ of \citet{minggaffke}. It implies that $\pG(p)\leq\pSP(p)$ for each $p\in\Pnull$, and taking suprema preserves this ordering.

\begin{example}[Only Gaffke rejects]\label[example]{ex:bernoulli-two}
Under a Bernoulli
null with success probability $1/63$ and a training fit of $32/63$,
one failure and one success give factors $(1/2,32)$ and $p$-values
\[
    \pG=47/1008\simeq0.0466,\qquad
    \pSP=4/65\simeq0.0615,\qquad
    \pUI=1/16=0.0625 .
\]
Here Gaffke universal inference alone crosses $5\%$.
For comparison, the vector $(4,4)$ has the same
product but gives $1/16$ under all three calibrations. Conditional on the fit, Gaffke has strictly
higher power at this level under every alternative success probability
in $(0,1)$, since each assigns positive probability to the mixed outcome.
\end{example}

\subsection{Rates and detection}\label{sec:misfit}

By \Cref{prop:chain}, Gaffke universal inference is at least as powerful as split universal inference. To quantify the gain, we compare the rates at which their $p$-values decay as the holdout grows. Let the holdout observations be i.i.d.\ under a law $H$ with density $h$ on $\mathbb R^d$, and add the subscript $n$ to the $p$-values computed on $X_1,\dots,X_n$. For a null density $p$, let $p_t=(1-t)p+t\hat q$, as in \Cref{sec:lrt-power}, and define
\[
 J(p)=\sup_{0<t<1}\E_H\log\{1-t+t\,\hat q(X)/p(X)\},\qquad J_*=\inf_{p\in\Pnull}J(p),\qquad D_*=\inf_{p\in\Pnull}\KL(h\|p).
\]
Since $1-t+t\,\hat q/p=p_t/p$ on $\{p>0\}$, $J(p)$ is the largest expected log-growth of a bet on the e-value $\hat q/p$. When $\KL(h\|p)<\infty$, it equals $\KL(h\|p)-\inf_{0\le t\le1}\KL(h\|p_t)$, the reduction in divergence from $h$ obtained by moving from $p$ toward $\hat q$.

\begin{theorem}[The cost of a misfitted alternative]\label[theorem]{thm:misfit}
Fix a null density $p$ with $h\ll p$, $\hat q\ll p$, and $\KL(h\|p)<\infty$. With the training fit held fixed, the following statements hold $H^\infty$-almost surely as $n$ tends to infinity.
\begin{enumerate}
\item[\rm (i)] $-n^{-1}\log p_{\mathrm{GUI},n}(p) \longrightarrow J(p)=\KL(h\|p)-\inf_{0\le t\le1}\KL(h\|p_t)$.
\item[\rm (ii)] $-n^{-1}\log p_{\mathrm{SUI},n}(p)\longrightarrow [\KL(h\|p)-\KL(h\|\hat q)]_+$, with limit zero if $\KL(h\|\hat q)=\infty$.
\item[\rm (iii)] If $U_n$ is a measurable function of $e(p)$ that is a valid $p$-value under every i.i.d.\ nonnegative ratio law of mean at most one for each $n$, then $\limsup_n -n^{-1}\log U_n\le J(p)$.
\end{enumerate}
\end{theorem}

The proof is in \Cref{app:fixed-null-misfit}, together with an example and an illustration. At this fixed null density, split universal inference loses rate according to the divergence from $h$ to $\hat q$, down to a rate of zero. Gaffke loses only the divergence to the closest mixture of $p$ and $\hat q$. When $h$ lies on this segment, the loss is zero and we recover the Gaffke rate in \Cref{thm:segment}.

For a composite null, $\pG\geq\pG(p)$ for every $p\in\Pnull$, so $\limsup_n -n^{-1}\log p_{\mathrm{GUI},n}\leq J_*$ almost surely. Since $\pG\leq\pUI$ on every dataset by \Cref{prop:chain}, the same bound holds for split universal inference. This bound holds for every null density, including those excluded by the assumptions of \Cref{thm:misfit} (\Cref{app:detection}). The next proposition describes when the rate $J_*$ is attained, which alternatives cannot be detected, and what a consistent fit $\hat q_n$ achieves.

\begin{proposition}[Which fitted alternatives can be detected]\label[proposition]{prop:detection}
Consider the composite null $\Pnull$ and the Gaffke universal inference $p$-value $p_{\mathrm{GUI},n}=\sup_{p\in\Pnull}p_{\mathrm{GUI},n}(p)$. For fits that change with $n$, let $\mathcal T_n$ be a training sample of size $m_n$, independent of the holdout, and let $\hat q_n(x)=\mathcal Q_n(\mathcal T_n,x)$ be jointly measurable in $\mathcal T_n$ and $x$, with $\|\hat q_n-h\|_{L^1}\to0$ in training probability.
\begin{enumerate}
\item[\rm (i)] If $\E_H\{\hat q(X)/p(X)\}\le1$ for some $p\in\Pnull$, then $H^n(p_{\mathrm{GUI},n}\le\alpha)\le\alpha$ for every $n$ and $0<\alpha<1$.
\item[\rm (ii)] With $\hat q_n$ and $D_*<\infty$, $\mathbb P(-n^{-1}\log p_{\mathrm{GUI},n}>D_*+\varepsilon)\to0$ for every $\varepsilon>0$.
\item[\rm (iii)] Suppose that there are a compact metric space $\Theta$ and a jointly upper semicontinuous function $a:\Theta\times\mathbb R^d\to[0,\infty]$ such that every $p\in\Pnull$ equals $a_\theta$ for some $\theta\in\Theta$, and every $a_\theta$ is bounded above $H$-almost everywhere by some member of $\Pnull$. Then, with $\hat q$ fixed, $-n^{-1}\log p_{\mathrm{GUI},n}\to J_*$ almost surely, and $J_*>0$ if and only if $\E_H\{\hat q(X)/p(X)\}>1$ for every $p\in\Pnull$. With $\hat q_n$, $-n^{-1}\log p_{\mathrm{GUI},n}\to D_*$ in joint probability, and $D_*=0$ exactly when $h$ agrees almost everywhere with a member of $\Pnull$. All limits allow $+\infty$.
\end{enumerate}
\end{proposition}

When $h\ll p$ and $\hat q\ll p$, the condition in part (i) says that $H$ lies in the half-space $\mathcal H_\ell$ of \eqref{eq:halfspace}, with $\ell=\hat q/p$, over which the test at $p$ is valid by \Cref{thm:validity}. When $h\notin\Pnull$, part (i) therefore describes alternatives against which the test is powerless, with power at most $\alpha$ at every sample size.

Under the compactness condition of part (iii), the Bahadur rate
of the Gaffke $p$-value, defined in \Cref{sec:lrt-power}, is
$J_*$ for a fixed fit $\hat q$. If $\hat q_n$ converges to $h$
in $L^1$, $-n^{-1}\log p_{\mathrm{GUI},n}$ converges in
probability to $D_*$. By part (ii), $D_*$ is the largest rate
attainable by any valid $p$-value based on the holdout, as the
proof uses only validity under a null density close to $h$.
Since $J(p)\leq\KL(h\|p)$ for every $p$, we have $J_*\leq D_*$.
When $D_*<\infty$, the gap $D_*-J_*$ is the cost of the misfit
of $\hat q$.
The proof is in \Cref{app:detection}.

To see what the split costs, suppose that the training fraction
$m_n/(n+m_n)$ tends to $\gamma\in[0,1)$. With an $L^1$-consistent
fit, the rate is $D_*$ per holdout observation and $(1-\gamma)D_*$
per observation in the full sample. In particular, splitting
incurs no loss in exponential rate if the training fraction
tends to zero.

\begin{example}[A second null density reverses the conclusion]\label[example]{ex:two-nulls}
Take the finite Bernoulli null with success probabilities $0.5$ and $0.8$, a true success probability $0.6$, and a fitted success probability $\rho$. At a null success probability $\pi$, with density $p_\pi$, $\E_H\{\hat q(X)/p_\pi(X)\}-1=(0.6-\pi)(\rho-\pi)/\{\pi(1-\pi)\}$, so $J_*>0$ exactly for $0.5<\rho<0.8$. With $\rho=0.75$, Gaffke attains $J_*=D_*=\KL\{\operatorname{Bern}(0.6)\|\operatorname{Bern}(0.5)\}$, while the rate of split universal inference is zero. At $n=200$ and level $5\%$, exact enumeration gives power $86.0\%$ for Gaffke, $64.2\%$ for SymPol and $10.9\%$ for split universal inference. With $\rho=0.9$, $\E_H\{\hat q(X)/p_{0.8}(X)\}=7/8$, so Gaffke's power is at most its level for every $n$, although $h$ lies on the segment from the nearest null density to $\hat q$.
\end{example}

The computations of the example are in \Cref{app:detection}.

\begin{remark}
\Cref{thm:misfit}(i) and \Cref{prop:detection} also hold
for SymPol universal inference (\Cref{app:sympol-rate}).
In particular, in \Cref{ex:two-nulls} with $\rho=0.75$,
SymPol attains the same exponential rate $D_*$ as
Gaffke despite the difference in power at $n=200$.
\end{remark}

\section{Computing the Gaffke p-value}\label{sec:computing}

In split universal inference, a null maximum likelihood estimator
on the holdout attains the supremum whenever it exists. Gaffke's
merger depends on the individual likelihood ratios, so evaluating
$\pG(p)$ at the null maximum likelihood estimator gives only a
lower bound on $\pG$. We give general bounds and apply them to two
irregular problems that motivated universal inference \citep{wrb}.

\subsection{Concavity and bounds on the null supremum}\label{sec:comp-bounds}

If split universal inference rejects, Gaffke's test also rejects
by \Cref{prop:chain}. If we find a null density $p$ with
$\pG(p)>\alpha$, we do not reject. To reject, it suffices to find an upper bound $U$ on
$\pG$ such that $U\leq\alpha$.

To obtain such a bound, fix the training fit $\hat q$ and the holdout
$x_1,\dots,x_n$. Write $q_i=\hat q(x_i)$ and assume
$0<q_i<\infty$. For each candidate density $p$, let
$y(p)=(\log p(x_i))_{i=1}^n$. Split universal inference maximizes the sum of these log densities. For Gaffke, the
corresponding objective is
\begin{equation}\label{eq:log-profile}
 F(y)=\log K_n\big((q_i e^{-y_i})_{i=1}^n\big),\qquad
 \log\pG=\sup_{p\in\Pnull}F(y(p)).
\end{equation}
The concavity of $F$ gives an upper bound on $\pG$ in terms of a
weighted null log-likelihood.

\begin{proposition}[Concavity and a bound on the null supremum]\label[proposition]{prop:comp-concavity}
The function $F$ in \eqref{eq:log-profile} is finite, concave, and
nondecreasing in each coordinate on $\mathbb R^n$. If
$\Pnull=\{p_\theta:\theta\in\Theta\}$ with $\Theta$ convex and each
$\theta\mapsto\log p_\theta(x_i)$ finite and concave on $\Theta$, then
$\theta\mapsto-F(y(p_\theta))$ is convex.

For any null family with finite log densities at the observations,
take a candidate $f\in\Pnull$, put $L=\exp F(y(f))$, and let $w$ be
any supergradient of $F$ at $y(f)$. Each $w_i$ is nonnegative. For any
upper bound $b$ on the weighted log-likelihood gain,
\begin{equation}\label{eq:comp-bound}
 b\ \geq\ \sup_{p\in\Pnull}\sum_{i=1}^n w_i\log\frac{p(x_i)}{f(x_i)}
 \quad\Longrightarrow\quad
 L\ \leq\ \pG\ \leq\ U:=\min\{1,L\exp(b)\}.
\end{equation}
\end{proposition}

For example, in a natural exponential family, each observed log density
is concave in the natural parameter. The proposition therefore applies
whenever the null restricts that parameter to a convex set. The proof
of the proposition is in Appendix~\ref{app:comp-concavity}. We compute $K_n$ by the recursion of \citet{varsi1973} and
the weights $w$ by differentiating it in reverse order.
Both steps together require $O(n^2)$ operations
(\Cref{app:recursion}).

\subsection{Gaussian mixture order}\label{subsec:gaussian-order}

Let $h$ denote the density of the observations. For a fixed $k\ge1$, we test
\begin{equation}\label{eq:mixture-null}
 H_0:\ h\in\mathcal M_k\qquad\text{against}\qquad H_1:\ h\notin\mathcal M_k,
\end{equation}
where
\[
 \mathcal M_k=\Big\{\sum_{j=1}^k\pi_j\phi_{\mu_j,s_j}:\ \pi_j\ge0,\ \sum_{j=1}^k\pi_j=1,\ \mu_j\in\mathbb R,\ s_j>0\Big\}
 \]
is the class of mixtures of at most $k$ Gaussians and $\phi_{\mu,s}$ is the $N(\mu,s^2)$ density, with $\phi=\phi_{0,1}$. For $k\geq2$, the unrestricted variances allow a component to collapse on a held-out observation, making the null likelihood unbounded \citep{chentanzhang}. Any test built on the product of the held-out ratios then needs a modification, such as a variance floor, which changes the null, or a smoothed likelihood \citep{seolindsay}. The next proposition shows that the $p$-value of unmodified split universal inference equals one on every holdout, whereas the Gaffke $p$-value can be small.

\begin{proposition}[Separated observations under a Gaussian mixture null]\label[proposition]{prop:comp-spikes}
Fix a proper fit $\hat q$ before observing the nonempty holdout, with $0<\hat q(x_i)<\infty$. For the null $\mathcal M_k$ with $k\geq2$, $\pUI=1$ on every holdout. If $N>k$ holdout observations have pairwise distances at least $2r>0$ and $\hat q(x_i)\geq a>0$ at each of them, then, with $c=\min\{1,\phi(1)/(ra)\}$,
\[
 \pG\leq\mathbb P\{\operatorname{Beta}(N-k+1,\,n+k-N)\leq c\}.
\]
\end{proposition}

The proof is in \Cref{app:mixtures}.

\begin{example}[Three separated observations]\label[example]{ex:three-centers}
Let $\hat q$ be the equal mixture of three normals with means
$-1$, $0$ and $1$ and common standard deviation $0.036$. Suppose
the holdout consists of these three points. For the null
$\mathcal M_2$, we have $\pUI=1$, and \Cref{prop:comp-spikes}
with $r=1/2$ and $a=\phi(0)/0.108$ gives
$\pG\leq3c^2-2c^3<0.047$, where $c=0.216e^{-1/2}$.
For the null density
$f=0.001\phi_{-1,10^{-6}}+0.999\phi_{1/2,1/2}$,
the largest subset mean is $A_2(e(f))\approx19.51$.
Thus $\pSP\geq\pSP(f)>0.051$, so only Gaffke universal
inference rejects at the $5\%$ level.
\end{example}

The bound is explicit, but it is informative only when $\hat q$ is sharply peaked at a few well-separated observations. For the null of at most two components, the next proposition bounds $\pG$ from above on a finite cover of the parameter space, and the bound converges to $\pG$ as the cover is refined.

\begin{proposition}[Upper bounds for the unrestricted two-component null]\label[proposition]{prop:comp-cover}
Let $k=2$, let $I=[\min_ix_i,\max_ix_i]$ have length $R>0$, and let $0<q_i=\hat q(x_i)<\infty$. Cover $[0,1]\times I^2\times[0,R]^2$, the range of $(\pi_1,\mu_1,\mu_2,s_1,s_2)$, by finitely many boxes $B$ that are products of closed intervals of positive length. Let $v_i(B)$ be the supremum of $f(x_i)$ over the densities $f\in\mathcal M_2$ with parameters in $B$. Then
\[
 \pG\leq U=\max_BK_n\big((q_i/v_i(B))_{i=1}^n\big),\qquad q_i/\infty=0,
\]
and $U\to\pG$ as the largest box diameter tends to zero. In particular, if $\pG<\alpha$, some finite cover gives $U\leq\alpha$, so the test rejects at level $\alpha$ after finitely many boxes.
\end{proposition}

For every density $f$ with parameters in $B$, $v_i(B)\geq f(x_i)$ at each site, and Gaffke's merger decreases in each ratio, so $K_n((q_i/v_i(B))_i)\geq K_n(e(f))$. The only loss is that the suprema $v_i(B)$ may come from different densities at different sites. As the boxes shrink, the parameters within a box become close, and $U$ approaches $\pG$. Each $v_i(B)$ has a closed form, given in the proof in
\Cref{app:mixtures}.
The construction extends to any $k$, but the parameter space then has dimension $3k-1$ and the number of boxes grows exponentially with it, so the cover is practical only for small $k$.

For Gaussian mixtures, the weights in \eqref{eq:comp-bound}
also suggest a reweighted EM algorithm. At the current
candidate, set $w=\nabla F(y)$ whenever $F$ is differentiable.
By the chain rule, the weighted log-likelihood
$\sum_i w_i\log p_\theta(x_i)$, with $w$ held fixed, has the
same gradient as the Gaffke objective at this candidate.
We therefore take an EM step on the weighted log-likelihood.
Since a full step can decrease the Gaffke objective, we halve
the step as needed and accept it only if the objective
increases. The resulting candidate gives a lower bound on
$\pG$, which suffices for nonrejection if it exceeds $\alpha$.

\begin{example}[A twelve-observation holdout]\label[example]{ex:twelve}
Let $k=2$, let $\hat q$ be the equal mixture of normals with means $-3.6$, $0$ and $4.4$ and standard deviation $0.8$, and let the holdout consist of each mean shifted by $-0.35$, $-0.05$, $0.20$ and $0.40$. Starting a reweighted EM search from two different null mixtures gives Gaffke values $0.022$ and $0.090$, both lower bounds on $\pG$, and the first alone would incorrectly suggest rejection at the $5\%$ level. A cover with about $7.4\times10^5$ boxes in \Cref{prop:comp-cover} gives the upper bound $U=0.10$. Hence $0.090\leq\pG\leq0.10$, and the test does not reject at the $5\%$ level.
\end{example}

In practice, one can first compute the closed-form bound of \Cref{prop:comp-spikes}, and run the cover of \Cref{prop:comp-cover} only if this bound exceeds $\alpha$.

Although the likelihood is unbounded over $\mathcal M_k$
for $k\geq2$, Gaffke universal inference with an
$L^1$-consistent fit $\hat q_n$ attains the exponential rate
$D_*=\inf_{f\in\mathcal M_k}\KL(h\|f)$, the largest rate
available to any valid test based on the holdout
(\Cref{prop:detection}(ii)--(iii)). We verify the compactness
condition for $\mathcal M_k$ in \Cref{app:detection-classes}.

\subsection{Log-concave nulls}\label{subsec:log-concave}
Let $h$ denote the density of the observations. We test whether $h$ is log-concave,
\[
 H_0:\ h\in\mathcal L_d\qquad\text{against}\qquad H_1:\ h\notin\mathcal L_d,
\]
where
\[
 \mathcal L_d=\Big\{e^{\varphi}:\ \varphi:\mathbb R^d\to[-\infty,\infty)\ \text{concave and upper semicontinuous},\ \int e^{\varphi}\,dx=1\Big\}
\]
is the class of upper-semicontinuous log-concave densities on $\mathbb R^d$.

On each split, \citet{dunnshape} compute the log-concave maximum likelihood estimator on the holdout, which gives the denominator of their split likelihood ratio. For Gaffke's test, we maximize $\pG(p)$ over the same class, which is infinite-dimensional.
Since the objective depends on $p$ only through its values at the holdout sites, the tent representation of \citet{cule} reduces this optimization to a finite-dimensional convex program with one height per distinct holdout site.

Let $C_x$ be the convex hull of the holdout. For proposed heights $y$,
let $h_y$ be the smallest concave function on $C_x$ with
$h_y(x_i)\geq y_i$ at every site. Write $Z(y)$ for the mass of $\exp h_y$
on $C_x$. A log-concave density can have log density at least $y_i$
at every site precisely when $Z(y)\leq1$, provided $C_x$ has positive
volume.

\begin{proposition}[Finite convex program for log-concavity]\label[proposition]{prop:comp-tent}
Suppose $C_x$ has positive $d$-dimensional volume and
$0<q_i<\infty$. Over the upper-semicontinuous log-concave Lebesgue
densities on $\mathbb R^d$,
\begin{equation}\label{eq:comp-tent}
 \log\pG=\sup_{y\in\mathbb R^n:\,\log Z(y)\leq0}F(y),\qquad
 Z(y)=\int_{C_x}\exp h_y(x)\,dx .
\end{equation}
The constraint function $\log Z$ is convex. Each feasible $y$ gives
a null density $\exp(h_y)/Z(y)$ on $C_x$, zero elsewhere, whose
observed log densities are at least $y_i$.
\end{proposition}

The proof is in \Cref{app:comp-tent}. When $n\leq d$, the holdout lies in a proper affine subspace and $\pG=1$. As in \citet{dunnshape}, we therefore take $n>d$, so that for continuous data $C_x$ has positive volume almost surely.

In one dimension, the tent is piecewise linear between consecutive sites. A feasible tent supplies the lower endpoint of \eqref{eq:comp-bound}, and an upper bound on a weighted sum of heights supplies the upper endpoint. In higher dimensions, we follow \citet{dunnshape} and test a one-dimensional projection, since the projections of a log-concave density are log-concave \citep[Proposition~1]{cule}. \citet{dunnshape} combine many axis-aligned or random directions, whereas we choose a single direction on the training sample, so that conditional on training the projected holdout density is log-concave under the null. We give the implementation in Appendix~\ref{app:shape-implementation}.

With an $L^1$-consistent fit $\hat q_n$, the test based on the
full $d$-dimensional observations attains the optimal exponential
rate $D_*=\inf_{f\in\mathcal L_d}\KL(h\|f)$. A test based on a
single projection need not attain this rate.
We verify the compactness condition of
\Cref{prop:detection}(iii) for $\mathcal L_d$ in
\Cref{app:detection-classes}.

\section{Simulation studies}\label{sec:simulations}

We compare Gaffke universal inference with split universal inference on the irregular problems of \Cref{subsec:gaussian-order,subsec:log-concave}. Since the split likelihood ratio depends on a single random partition, we also include subsampled universal inference \citep{wrb,dunn}, which averages the split likelihood ratios of many partitions. It often outperforms a single split, as in the Gaussian settings studied by \citet{dunn}, which makes it the natural benchmark, although there is no ordering between the two $p$-values. For $B$ random partitions, let $\hat q_s$ be the density fitted on the training part of partition $s$ and $I_s$ the indices of its holdout. Subsampled universal inference uses
\begin{equation}\label{eq:ssui}
 E_s=\inf_{p\in\Pnull}\prod_{i\in I_s}\frac{\hat q_s(X_i)}{p(X_i)},\qquad
 \bar E=\frac1B\sum_{s=1}^BE_s,\qquad \pSS=\min\{1,1/\bar E\}.
\end{equation}
Each $E_s$ is an e-value, with null expectation at most one, so $\bar E$ is also an e-value even though the holdouts overlap, and $\pSS$ is valid by Markov's inequality.

\begin{remark}
Although no ordering holds on every dataset, the $e$-power of subsampled universal inference, the expected logarithm of its e-value under the alternative \citep{ramdaswang}, is at least that of a single split.
\end{remark}

We use $B=100$ half-splits, including the split shared by
the single-split tests. We denote the full sample size
by $N$, so that each holdout has size $n=N/2$. All tests
are at level $\alpha=0.05$. When a $p$-value is computed
through lower and upper bounds $L$ and $U$, we reject if
$U\leq\alpha$ and do not reject if $L>\alpha$. We say
that the decision remains open if $L\leq\alpha<U$ at the
end of the computation.

\subsection{Testing the order of a Gaussian mixture}\label{sec:mixture-order-experiment}

We test whether $h\in\mathcal M_2$, against alternatives with three components,
\[
 h=\sum_{j=1}^3\pi_j\phi_{\mu_j,0.8},\qquad\sum_{j=1}^3\pi_j=1,\qquad(\mu_1,\mu_2,\mu_3)=s(-3.6,0,4.4),
\]
with $s\in\{0.75,1,1.5\}$ and either equal weights or weights $(0.45,0.10,0.45)$. A larger $s$ separates the components further. Size is assessed under the seven null laws in $\mathcal M_2$ of \Cref{tab:mixture-null-design}. For each law and each sample size $N\in\{20,30,50,80,132\}$, we draw 1,000 datasets. Under this null, split and subsampled universal inference cannot reject (\Cref{prop:comp-spikes}), so we also include their smoothed versions \citep{seolindsay,wrb}. The fitted density $\hat q$ is a Gaussian kernel density estimate on the training half, whose bandwidth maximizes the leave-one-out likelihood. For the smoothed tests, the width of the smoothing kernel is chosen on a second split of the training half, without using the holdout (\Cref{app:mixture-order-details}). We also include a full-sample parametric bootstrap \citep{mclachlan1987}, with a variance penalty of the form studied by \citet{chentanzhang} to keep the likelihood bounded. It compares the increase in penalized log-likelihood from two to three components with its distribution over 199 samples drawn from the fitted null, refitting both orders on each sample. A related bootstrap for the order of a normal mixture is studied by \citet{kasaharashimotsu}.

\begin{figure}[!t]
\centering
\includegraphics[width=\linewidth]{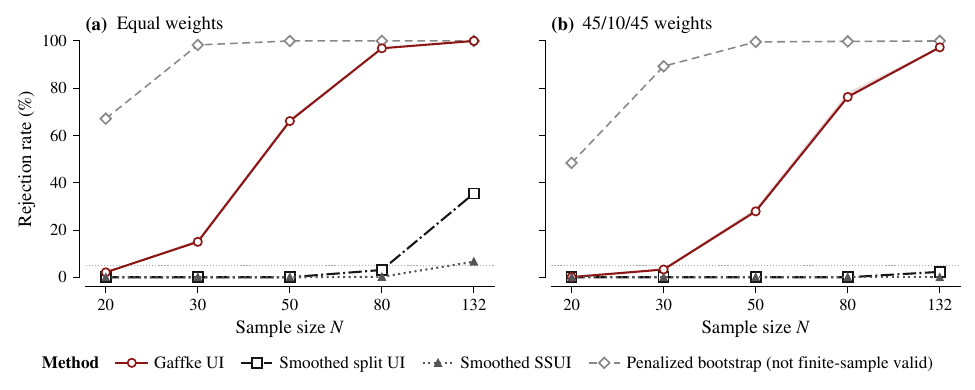}
\caption{Power for testing at most two Gaussian components against three at the 5\% level (dotted line). The alternatives have means $1.5\times(-3.6,0,4.4)$ and common standard deviation $0.8$, with equal weights in (a) and weights $(0.45,0.10,0.45)$ in (b). Each point uses 1,000 samples of size $N$. Gaffke, smoothed split and smoothed subsampled universal inference (UI) use a Gaussian kernel estimate fitted on half the sample, with 100 splits for subsampled UI (SSUI). The bootstrap uses the full sample and a variance penalty. Lines show verified rejection rates. The upper edge of the band counts all open Gaffke decisions as rejections. Without smoothing, split UI and SSUI never reject.}
\label{fig:mixture-power}
\end{figure}

\begin{table}[!t]
\centering
\small
\setlength{\tabcolsep}{3.7pt}
\begin{tabular}{@{}lrlrl@{}}
\toprule
 & \multicolumn{2}{c}{$N=20$} & \multicolumn{2}{c}{$N=80$} \\
\cmidrule(lr){2-3}\cmidrule(lr){4-5}
Method & Size & Attaining null & Size & Attaining null \\
\midrule
\shortstack[l]{Gaffke UI, smoothed split UI\\and smoothed SSUI} & 0 [0.30] & --- & 0 [0.30] & --- \\
Penalized bootstrap & 7.5 (0.8) & Narrow component & 6.0 (0.8) & Rare wide, distinct means \\
EM test (\texttt{MixtureInf2.0}) & 67.5 (1.5) & Narrow component & 97.4 (0.5) & Narrow component \\
\bottomrule
\end{tabular}
\setlength{\abovecaptionskip}{14pt}
\caption{Worst observed size (\%) of the tests of Gaussian mixture order across the seven null laws of \Cref{tab:mixture-null-design}, at the nominal 5\% level, with 1,000 datasets per law and sample size, and the null law attaining it. Gaffke universal inference (UI), smoothed split UI and smoothed subsampled UI (SSUI) use a Gaussian kernel density estimate fitted on the training half. The EM test is that of \citet{chen2012order}, computed with the authors' package. Parentheses give Monte Carlo standard errors, and brackets give the exact one-sided 95\% binomial upper limit when no dataset is rejected.}
\label{tab:mixture-size}
\end{table}

In \Cref{fig:mixture-power}, Gaffke universal inference rejects more often than both smoothed tests at the larger sample sizes. With equal weights, its verified rejection rate rises from 15.0\% at $N=30$ to 66.1\% at $N=50$ and 96.9\% at $N=80$, whereas the smoothed tests reject on at most 4.2\% of the datasets at $N=80$, even counting their open decisions as rejections. At $N=132$, smoothed split and subsampled universal inference reject on 35.5\% and 6.6\% of the datasets, and on at most 43.0\% and 67.6\% when their open decisions are counted, against 100\% for Gaffke universal inference. With 10\% of the mass on the middle component, the alternative is closer to a two-component mixture and the gap widens, with 97.3\% for Gaffke universal inference at $N=132$ against at most 5.3\% for the smoothed tests.

\Cref{app:mixture-order-details} compares Gaffke and SymPol
universal inference on the same datasets and splits.
\Cref{app:mixture-comparison} examines the effect of smoothing
on Gaffke universal inference.

On each dataset, a two-component mixture fitted to the holdout by EM gives a lower bound on $\pG$. We refine the cover of \Cref{prop:comp-cover} until a lower bound exceeds $0.05$ or an upper bound is at most $0.05$. We allow up to $2{,}036{,}002$ boxes per profile. The lower edge of the shaded band counts only verified rejections. The upper edge also counts open decisions. The rejection rate for the exact $\pG$ lies between the two. With equal weights, separation $s=1.5$ and $N=80$, we verify all 1,000 decisions. The median runtime is 0.10 seconds per dataset. When the middle component has weight $0.10$, 1.9\% of the decisions remain open. The median runtime is 0.23 seconds and the rejection rate on these datasets lies between 76.3\% and 78.2\%.

The penalized bootstrap rejects on 67.1\% of the datasets already at $N=20$ with equal weights. At $N=132$ with equal weights, both the bootstrap and Gaffke universal inference reject on all 1,000 datasets. The bootstrap calibration is only asymptotic and its size can exceed the nominal level (\Cref{tab:mixture-size}). Its highest observed rejection rate under the null is 7.5\%, at $N=20$ with a narrow component (\Cref{app:mixture-order-details}). We also applied the full-sample EM test of \citet{chen2012order} through the authors' package \texttt{MixtureInf2.0} \citep{mixtureinf2}, which calibrates its statistic by an asymptotic $\chi^2_4$ distribution. Its size reaches 67.5\% at $N=20$ and 97.4\% at $N=80$ under the null with a narrow component, and it exceeds the nominal level under every null law at $N=20$. The only verified rejection by a finite-sample test under the seven null laws occurs for Gaffke universal inference at $N=132$ under the null with a narrow component (one of 1,000 datasets, \Cref{app:mixture-order-details}).

\FloatBarrier

\subsection{Testing log-concavity}\label{sec:log-concavity-study}

\begin{figure}[!htb]
\centering
\includegraphics[width=\linewidth]{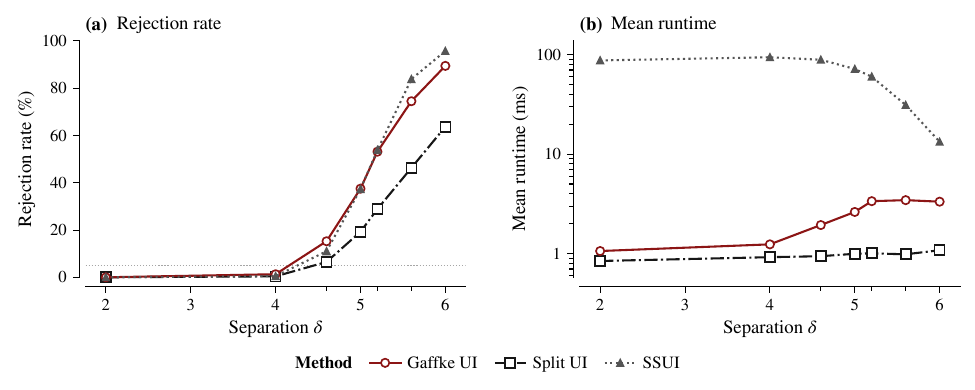}
\caption{Tests of log-concavity on 2,000 samples of size 100 per separation $\delta$ from an equal mixture of $N(-\delta/2,1)$ and $N(\delta/2,1)$. Gaffke UI, split UI and SSUI are Gaffke, split and subsampled universal inference, with a Gaussian kernel estimate of bandwidth $0.5$ fitted on half the sample. Panel (a) shows size at $\delta=2$ and power at $\delta>2$. The dotted line marks the 5\% level. Monte Carlo standard errors are at most 1.12 percentage points. Panel (b) shows mean runtime per sample in milliseconds on a log scale. SSUI stops before 100 splits if rejection is certain.}
\label{fig:logconcave-power}
\end{figure}

We test whether $h\in\mathcal L_1$ against equal mixtures $\tfrac12\phi_{-\delta/2,1}+\tfrac12\phi_{\delta/2,1}$, which are log-concave exactly when $\delta\leq2$. Size is assessed under the boundary mixture with $\delta=2$, the standard Gaussian, the gamma distribution with shape two and scale one, and the standard Laplace distribution. For each law, we draw 2,000 datasets of 100 observations and split each in half. The fitted density $\hat q$ is a Gaussian kernel density estimate with bandwidth $0.5$, and the Gaffke $p$-value is computed with the convex program of \Cref{prop:comp-tent}, whose bounds left no decision open (\Cref{app:shape-verification}).
Gaffke universal inference is more powerful than split universal inference at every separation $\delta>2$ in \Cref{fig:logconcave-power}, with 15.3\% against 6.5\% at $\delta=4.6$ and 89.5\% against 63.7\% at $\delta=6$. Compared with subsampled universal inference, it is more powerful at moderate separations, with 15.3\% against 11.0\% at $\delta=4.6$ (paired difference 4.3 points, standard error 0.8), similar at $\delta=5$ and $5.2$, and less powerful at large separations, with 74.5\% against 83.9\% at $\delta=5.6$. Its mean runtime stays below 4 milliseconds, against 13 to 94 milliseconds for subsampled universal inference. Under each of the four log-concave null laws, no test rejected on any of the 2,000 datasets.

\begin{figure}[!tb]
\centering
\includegraphics[width=0.7\linewidth]{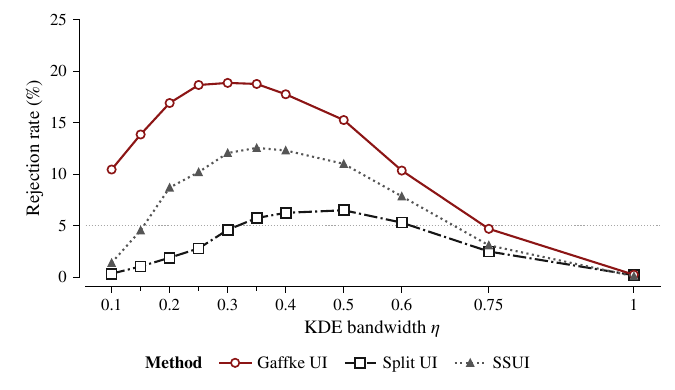}
\caption{Rejection rate of the tests of log-concavity at the 5\% level against the bandwidth $\eta$ of the Gaussian kernel density estimate fitted on the training half. The data are 100 observations from the equal mixture of $N(-2.3,1)$ and $N(2.3,1)$, with the same 2,000 datasets and splits at each of 11 bandwidths. Gaffke UI, split UI and SSUI are Gaffke, split and subsampled universal inference, with 100 splits for SSUI. The dotted line marks the 5\% level. Monte Carlo standard errors are at most 0.88 percentage points.}
\label{fig:bandwidth}
\end{figure}

The bandwidth $\eta$ of $\hat q$ affects the three tests differently (\Cref{fig:bandwidth}). At $\delta=4.6$, the rejection rates of Gaffke universal inference are similar at bandwidths $0.25$, $0.30$ and $0.35$ (18.65\%, 18.85\% and 18.75\%, respectively). At bandwidth $0.2$, it rejects on 16.9\%, against 1.9\% for split universal inference and 8.7\% for subsampled universal inference. The paired difference with subsampled universal inference is 8.2 percentage points (standard error 0.83). A narrow kernel assigns little density to held-out observations far from the training points, and a single small ratio is enough to make the product small, whereas Gaffke's merger is less affected. On the 300 holdouts where Gaffke universal inference rejects and split universal inference does not, the median smallest ratio at the null maximum likelihood estimator is 0.010. At bandwidth $1$, all three rejection rates are at most 0.25\%. Under the boundary null, the only rejections occur on a single dataset, for Gaffke universal inference at bandwidths $0.10$ and $0.15$.

In \Cref{app:shape-verification}, we also compare Gaffke and
SymPol universal inference at the same separations and bandwidths.

\FloatBarrier

\section{Discussion}\label{sec:discussion}

We have introduced the Gaffke likelihood ratio test of $P$ against
$Q$ and established its robustness to misspecification of either
law. The Neyman--Pearson test remains most powerful at $Q$,
but can lose its entire rate under arbitrarily small departures
from $Q$. For Gaffke's test, enlarging the null from $P$ to
$\mathcal H_\ell$ costs no Bahadur efficiency along the segment from
$P$ to $Q$.\\
In universal inference, misspecification of the alternative
arises naturally from estimating it on a training sample.
For any common split and fitted density, the pointwise ordering
of the three mergers gives $\pG\leq\pSP\leq\pUI$.
With a consistent fit, Gaffke universal inference attains
the largest exponential rate available to any valid test based
on the holdout under the conditions of \Cref{prop:detection}.
At a fixed $p$, however, a smaller $\KL(h\|\hat q)$ need not
give a larger rate, since the loss depends on the divergence
from $h$ to the closest mixture of $p$ and $\hat q$
(\Cref{thm:misfit}). This raises the question of whether
fitting the alternative specifically for testing can further
improve power.\\
Gaffke universal inference is particularly attractive when
$\hat q$ assigns little density to some held-out observations,
as in our bandwidth experiment for log-concavity. Here the
supremum reduces to a finite-dimensional convex program.
In this experiment, Gaffke was faster than subsampled universal
inference throughout, more powerful at moderate separations
and less powerful at large ones. For Gaussian mixtures with
unrestricted variances, Gaffke can reject without modifying
the likelihood, whereas split and subsampled universal inference
never reject. Since the number of boxes grows exponentially
with the number of components $k$, it would be useful to bound
$\pG$ without covering the full $(3k-1)$-dimensional parameter
space.\\
To reduce the dependence on a particular split, \citet{wrb}
average e-values over repeated splits. For Gaffke, one can
take twice the mean of the split $p$-values
\citep{vovkwang2020} or exploit their exchangeability to
improve on this rule \citep{gasparin2025}. Both approaches
incur a cost of calibration. It may be possible to reduce this
cost by exploiting the dependence induced by overlapping
holdouts.\\
Of the two sources of conservatism in split universal inference,
we have addressed the product merger. With a consistent fit,
the training fraction can tend to zero without loss in
exponential rate under a fixed alternative
(\Cref{prop:detection}). In finite samples, a larger holdout
leaves fewer observations for fitting the alternative
\citep[see][for an analysis of this trade-off]{strieder2022}. Whether the robustness of Gaffke
universal inference to a misfitted alternative favors a smaller
training fraction remains an open question.

\section*{Acknowledgments}

AI tools were used during the preparation of this manuscript
to assist with language editing, presentation, coding, and
mathematical exploration. The authors take full responsibility
for the technical content and conclusions.

\setlength{\bibsep}{3pt plus 1pt minus 1pt}

\appendix
\clearpage
\section{The Gaffke likelihood ratio test}\label[appendix]{app:lrt-proofs}

\subsection{Validity over the half-space}\label[appendix]{app:validity}

\begin{proof}[Proof of \Cref{thm:validity}]
Validity follows by applying the theorem of \citet{vlassis} to the independent e-variables $E_i=\ell(X_i)$, since $\E_{R_i}\ell\le1$ for each $i$.

For the converse, let $Z_0,Z_1,\dots$ be independent standard exponential variables, independent of the data. Normalizing the first $n+1$ of them gives the Dirichlet weights in \eqref{eq:gaffke}, so that, conditionally on the data,
\[
 p_{\mathrm G,n}=\mathbb P_Z\Big(\frac{\sum_{i=1}^n Z_i\ell(X_i)}{Z_0+\sum_{i=1}^n Z_i}\le1\Big).
\]
Under the joint law of the data and the weights,
\[
 \frac{\sum_{i=1}^n Z_i\ell(X_i)}{Z_0+\sum_{i=1}^n Z_i}\longrightarrow\E_R\ell>1\qquad\text{almost surely}.
\]
Indeed, the denominator divided by $n$ tends to one, and when $\E_R\ell<\infty$ the numerator divided by $n$ tends to $\E_R\ell$ by independence and the strong law. When $\E_R\ell=\infty$, apply the strong law to $\{Z_i\ell(X_i)\}\wedge j$ for each positive integer $j$ and let $j$ increase. By Fubini's theorem, for almost every data sequence the convergence holds for almost every sequence of weights. Dominated convergence applied to the indicator that the ratio is at most one then gives $p_{\mathrm G,n}\to0$ almost surely.
\end{proof}

\begin{proposition}[Divergence along a segment]\label[proposition]{prop:halfspace}
Suppose $\KL(Q\|P)<\infty$ and $R\ll P$. Then $R\in \mathcal H_\ell$ if and only if $s\mapsto\KL\{Q\,\|\,(1-s)P+sR\}$ is nondecreasing on $[0,1]$. Equivalently, $P$ minimizes the divergence from $Q$ over the segment from $P$ to $R$.
\end{proposition}

\begin{proof}[Proof of \Cref{prop:halfspace}]
Let $r=dR/dP$ and $h(s)=\KL\{Q\,\|\,(1-s)P+sR\}$. The function $h$ is convex. For $0<s<1$, the mixture dominates $(1-s)P$, so $h(s)\le h(0)-\log(1-s)<\infty$. Subtracting its value at zero gives $h(s)-h(0)=-\E_Q\log\{1+s(r-1)\}$. As $s\downarrow0$, the difference quotients $s^{-1}\log\{1+s(r-1)\}$ increase to $r-1$ and are bounded below by $-2$ for $s\le1/2$, so monotone convergence gives the right derivative $h'(0^+)=1-\E_Qr=1-\E_R\ell$, possibly $-\infty$. A convex function on $[0,1]$ is nondecreasing exactly when its right derivative at zero is nonnegative.
\end{proof}

\subsection{Efficiency over the segment}\label[appendix]{app:efficiency}

\begin{lemma}[Gaffke's product bound]\label[lemma]{lem:product-bound}
For every $e\in[0,\infty)^n$,
\[
 K_n(e)\le\Big\{\max_{0\le t\le1}\prod_{i=1}^n(1-t+te_i)\Big\}^{-1}.
\]
\end{lemma}

Note that the right-hand side is the nonparametric likelihood
ratio statistic of \citet{wangzhao2003} applied to
the individual e-values.

\begin{proof}[Proof of \Cref{lem:product-bound}]
We give a geometric proof of this bound from \citet{gaffke}, also discussed by \citet{minggaffke}. The vector $(D_1,\dots,D_n)$ is uniform on $\Delta_n=\{u\ge0:\sum_iu_i\le1\}$, so $K_n(e)$ is $n!$ times the volume of $\{u\in\Delta_n:\sum_ie_iu_i\le1\}$. On that set, $\sum_i(1-t+te_i)u_i\le1$, so the diagonal change of coordinates $v_i=(1-t+te_i)u_i$ maps it into $\Delta_n$. When all factors are positive, its determinant gives $K_n(e)\prod_i(1-t+te_i)\le1$, and a zero factor satisfies this inequality directly. Maximize over $t$.
\end{proof}

\begin{proof}[Proof of \Cref{thm:segment}]
Fix $t$ and put $d=\KL(Q_t\|P)$. \Cref{lem:product-bound} gives $-\log p_{\mathrm G,n}\ge\log\Lambda_{n,t}$ pointwise. Under $Q_t$, $n^{-1}\log\Lambda_{n,t}\to d$ by the strong law. The ratio $\ell_t$ is finite and strictly positive $Q_t$-almost surely, even at $t=1$ when $P(\ell=0)>0$. The negative part of $\log\ell_t$ is $Q_t$-integrable since $x(\log x)^-\le1/\mathrm e$ for $x>0$, and the positive part is integrable since $d<\infty$.

For the converse, let $U_n$ be any $p$-value valid under $P^n$. For each $\eta>0$, a change of measure gives
\[
 Q_t^n\big(U_n\le e^{-n(d+2\eta)},\ \Lambda_{n,t}\le e^{n(d+\eta)}\big)\le e^{n(d+\eta)}P^n\big(U_n\le e^{-n(d+2\eta)}\big)\le e^{-n\eta}.
\]
By the strong law, the second event holds eventually almost surely, so the Borel--Cantelli lemma gives $\limsup_n(-n^{-1}\log U_n)\le d+2\eta$. Letting $\eta\downarrow0$ along a countable sequence proves the converse, and applying it to $p_{\mathrm G,n}$ gives the matching upper rate.

Finally, $\E_R\ell_t=1-t+t\E_R\ell\le1$ for $R\in \mathcal H_\ell$. If $\KL(Q_t\|R)<\infty$, Jensen's inequality under $Q_t$ applied to $\ell_t/(dQ_t/dR)$, whose expectation is at most $\E_R\ell_t$, gives
\[
 \KL(Q_t\|R)\ge\E_{Q_t}\log\ell_t-\log\E_R\ell_t\ge d,
\]
and the bound holds trivially if $\KL(Q_t\|R)=\infty$. Equality in the infimum follows by taking $R=P$.
\end{proof}

\begin{proof}[Proof of \Cref{thm:exact-tail-loss}]
Put $Y=\log\ell(X)$. On $(0,1)$, differentiation gives $\psi'(\lambda)=\E_{P_\lambda}Y$ and $\psi''(\lambda)=\operatorname{Var}_{P_\lambda}(Y)>0$, where the variance is positive because $P\ne Q$ and $P_\lambda$ is equivalent to $P$ for $0<\lambda<1$. The Laplace transform is finite on $[0,1]$ by H\"older's inequality. The finite endpoint divergences make $Y$ integrable under both $P$ and $Q$, and the bound $|Y|e^{\lambda Y}\le|Y|(1+e^Y)$ gives the one-sided derivatives $\psi'(0+)=\E_PY$ and $\psi'(1-)=\E_QY$. Consequently $a_t=\E_{Q_t}Y=(1-t)\psi'(0+)+t\psi'(1-)$ lies strictly between them, which proves the existence and uniqueness of $\lambda_t$.

Write $T_n=n^{-1}\sum_iY_i$, and for a realized sequence from $Q_t$ write $z_n=T_n(x_{1:n})$, so that $z_n\to a_t$ almost surely and $p_{\mathrm{LR},n}=P^n(T_n\ge z_n)$. The exponential Markov inequality at $\lambda_t$ gives
\[
 P^n(T_n\ge z_n)\le\exp\{-n[\lambda_tz_n-\psi(\lambda_t)]\}.
\]
For the matching lower bound, fix $\lambda_t<\lambda<1$, put $b=\psi'(\lambda)>a_t$, and choose $0<\delta<b-a_t$. Eventually $\{|T_n-b|\le\delta\}\subseteq\{T_n\ge z_n\}$, and a change of measure on the smaller event gives
\[
 P^n(T_n\ge z_n)\ge\exp\{-n[\lambda(b+\delta)-\psi(\lambda)]\}\,P_\lambda^n(|T_n-b|\le\delta),
\]
where the last probability tends to one by the strong law under $P_\lambda$. Letting $\delta\downarrow0$ and then $\lambda\downarrow\lambda_t$, the exponent is $\lambda_ta_t-\psi(\lambda_t)=\KL(P_{\lambda_t}\|P)$. Integrating $\log(dP_{\lambda_t}/dP)$ under $Q_t$ gives the same number by moment matching, which proves the divergence identity.

For finite sample spaces, the same argument appears in
the thesis of \citet[proof of Lemma~2.2.4]{montufar2012}.
Zero loss requires $Q_t=P_{\lambda_t}$, that is, $1-t+tu=e^{-\psi(\lambda_t)}u^{\lambda_t}$ on the essential range of $\ell$. A strictly concave function and an affine function agree at most twice, so the loss is positive when the range has at least three points. For two distinct positive values $u_0<u_1$, both $\Lambda_n$ and $\Lambda_{n,t}$ are strictly increasing in the number of observations equal to $u_1$, so their upper-tail $p$-values agree exactly.
\end{proof}

\subsection{Alternatives beyond the design alternative}\label[appendix]{app:beyond}

Consider the ray $Q_t=P+t(Q-P)$ for $t\geq0$. Write
$m=\operatorname*{ess\,inf}_P\ell$, so that $0\leq m<1$ since $P\ne Q$.
We may set $\ell=m$ wherever $\ell<m$, since this changes $\ell$
only on a $P$-null set. The function $\ell_t=1+t(\ell-1)$ integrates
to one and is nonnegative $P$-almost surely exactly when $t\leq t_*=(1-m)^{-1}$. Thus the ray
extends beyond $Q$ through probability laws exactly when $m>0$.
For every $0<t\leq t_*$ the half-space is unchanged, since
$\E_R\ell_t-1=t(\E_R\ell-1)$ for $R\ll P$.

\begin{proposition}[Beyond the design alternative]\label[proposition]{prop:beyond}
Suppose $m>0$, and let $X_1,X_2,\dots$ be independent and identically distributed from $Q_t$ with $1<t\le t_*$ and $\KL(Q_t\|P)<\infty$. Then almost surely
\[
 -n^{-1}\log p_{\mathrm G,n}\longrightarrow\KL(Q_t\|P)-\KL(Q_t\|Q).
\]
Applying Gaffke's merger instead to the endpoint ratios $\ell_*=(\ell-m)/(1-m)$ gives a test that is valid over $\mathcal H_\ell$, attains the rate $\KL(Q_t\|P)$ at every $0\le t\le t_*$ with $\KL(Q_t\|P)<\infty$, and has a $p$-value no larger than $p_{\mathrm G,n}$ whenever every observed ratio is at least $m$.
\end{proposition}

\begin{proof}[Proof of \Cref{prop:beyond}]
For $e$ with positive entries, the change of variables $v_i=e_iu_i$ in the simplex representation of $K_n$ interchanges the constraints $\sum_iu_i\le1$ and $\sum_ie_iu_i\le1$, and its Jacobian gives the identity
\[
 K_n(e)\prod_{i=1}^ne_i=K_n(1/e_1,\dots,1/e_n).
\]
For $1<t\le t_*$, we have $\ell\ge m>0$ $Q_t$-almost surely, and
\[
 \E_{Q_t}(1/\ell)=\E_P\{(1-t+t\ell)/\ell\}=t-(t-1)\E_P(1/\ell)\le1,
\]
since $\E_P(1/\ell)\ge1/\E_P\ell=1$ by Jensen's inequality. The variables $1/\ell(X_i)$ are thus independent e-variables under $Q_t$, and $K_n(1/\ell(X_1),\dots,1/\ell(X_n))$ is a valid $p$-value under $Q_t^n$. For each $\eta>0$, the probability that it is at most $e^{-n\eta}$ is at most $e^{-n\eta}$, so by the Borel--Cantelli lemma its negative logarithm divided by $n$ tends to zero almost surely. By the identity and the strong law,
\[
 -n^{-1}\log p_{\mathrm G,n}=n^{-1}\sum_{i=1}^n\log\ell(X_i)-n^{-1}\log K_n\{1/\ell(X_1),\dots,1/\ell(X_n)\}\longrightarrow\E_{Q_t}\log\ell,
\]
and $\E_{Q_t}\log\ell=\KL(Q_t\|P)-\KL(Q_t\|Q)$, where $\KL(Q_t\|Q)$ is finite because $dQ_t/dQ=t-(t-1)/\ell\le t$.

For the endpoint ratios, $\ell_*=\ell_{t_*}=dQ_{t_*}/dP$, and $Q_t=(1-t/t_*)P+(t/t_*)Q_{t_*}$ lies on the segment from $P$ to $Q_{t_*}$, so \Cref{thm:segment} with $Q_{t_*}$ in place of $Q$ gives the rate $\KL(Q_t\|P)$. Validity over $\mathcal H_\ell$ holds because the half-space is the same for $\ell_*$. For the comparison, write the Dirichlet weights through independent standard exponential variables $Z_0,\dots,Z_n$. For fixed $e_i\ge m$ and $0<s\le t_*$,
\[
 K_n\{1+s(e_1-1),\dots,1+s(e_n-1)\}=\mathbb P\Big\{\sum_{i=1}^n(e_i-1)Z_i\le Z_0/s\Big\},
\]
which is nonincreasing in $s$. Comparing $s=1$ with $s=t_*$ completes the proof.
\end{proof}

\section{Gaffke universal inference}\label[appendix]{app:ui-proofs}

\subsection{Validity and uniform improvement}\label[appendix]{app:chain}

We take measurable versions of the densities with respect to a common
$\sigma$-finite measure $\mu$ and assume that the suprema defining the
$p$-values are measurable. We take $h$ and the fitted densities finite
and set $0/0=0$, $b/0=\infty$ for $b>0$ and $b/\infty=0$ for finite
$b\geq0$. An infinite ratio gives both $K_n$ and $\SymPol_n$ value
zero. If the fitted likelihood vanishes, we set $\pUI(p)=1$
for every $p$ and both expressions for $\pUI$ in \eqref{eq:pui}
to one.

\begin{proof}[Proof of \Cref{prop:chain}]
For finite ratios, \citet[Theorem~2.3]{minggaffke} give $K_n(e)A_k(e)\leq1$ for every $k=0,\dots,n$. Taking the largest $A_k(e)$ gives $K_n(e)\leq\SymPol_n(e)$. Since $A_0(e)=1$ and $A_n(e)=\prod_{i=1}^n e_i$, we also have $\SymPol_n(e)\leq\min\{1,1/\prod_i e_i\}$. If a ratio is infinite,
the first two $p$-values at that candidate are zero, so the same
ordering holds. Taking suprema over $p\in\Pnull$ preserves the ordering.

Conditional on $\mathcal T$, the fitted density $\hat q$ is fixed and the holdout observations remain independent. Under any $P\in\Pnull$ with density $p$, each ratio $e_i(p)$ has conditional mean at most one. Since $\pG\geq K_n(e(p))$, Gaffke's merger theorem gives
\[
 P\{\pG\leq\alpha\mid\mathcal T\}
 \leq P\{K_n(e(p))\leq\alpha\mid\mathcal T\}\leq\alpha.
\]
The two larger $p$-values inherit this guarantee. Inverting the three tests at the same level gives the stated confidence-set inclusions.
\end{proof}

\subsection{The cost of a misfitted alternative}\label[appendix]{app:fixed-null-misfit}

\begin{figure}[!htbp]
\centering
\includegraphics[width=0.88\linewidth]{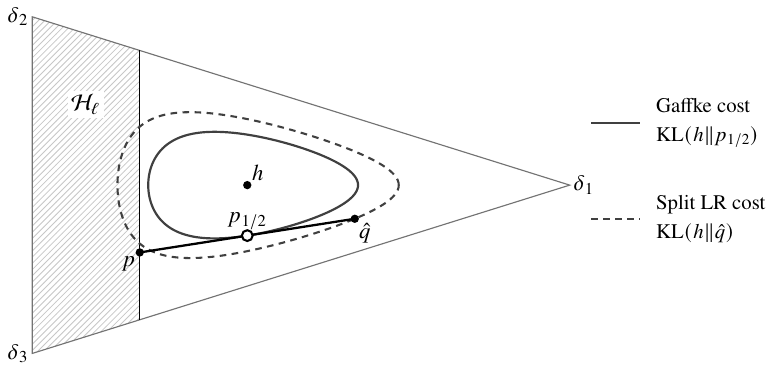}
\caption[The cost of a misfitted alternative]{The inner contour of divergence from $h$ touches the segment at its midpoint. The outer contour passes through $\hat q$. The hatched region $\mathcal H_\ell$ contains all urn laws with red probability at most $0.2$.}
\label{fig:lrt-geometry}
\end{figure}

\begin{example}[A fit that overestimates the change]
Suppose we draw balls independently with replacement from an urn containing red, white, and black balls. We fit an alternative $\hat q$ on the training draws and use the holdout draws to test the candidate null $p=(0.2,0.2,0.6)$. Suppose the training fit is $\hat q=(0.6,0.1,0.3)$ and the true proportions are $h=(0.4,0.3,0.3)$. The fit correctly predicts an increase in red draws but overestimates its size. \Cref{fig:lrt-geometry} shows the segment from \Cref{fig:halfspace} for this urn. Every mixture on the segment has the same white-to-black ratio, so the closest mixture to $h$ in KL divergence is the one that gets the red proportion right. This is the midpoint $p_{1/2}=(0.4,0.15,0.45)$. Gaffke pays for the remaining error in the white and black proportions. Split universal inference also pays for predicting too many red draws. The resulting rates are $0.105$ for Gaffke and $0.024$ for the split test.
\end{example}

The proofs of \Cref{thm:misfit,prop:detection} use the same upper
bound on the rate. A merger sees the data only through the ratios
$\hat q(X_i)/p(X_i)$. Under any law of these ratios with mean at
most one, the merger must give a valid $p$-value. The next lemma
identifies the closest such law in KL divergence. It applies even
when $\KL(h\|p)$ is infinite.

\begin{lemma}[Information bound for a law of ratios]\label[lemma]{lem:ratio-bound}
Let $F$ be a probability law on $[0,\infty]$, let $Y\sim F$ and let
$\mathcal C$ be the laws on this space with mean at most one. Then
\[
 j(F):=\sup_{0<t<1}\E_F\log(1-t+tY)
      =\inf_{\nu\in\mathcal C}\KL(F\|\nu).
\]
Moreover, $j(F)>0$ if and only if $\E_FY>1$. If $U_n$ is a measurable
function of $Y_1,\ldots,Y_n$ that is a valid $p$-value under
$\nu^n$ for every $\nu\in\mathcal C$ and every $n$, then
$\limsup_n -n^{-1}\log U_n\leq j(F)$ almost surely for i.i.d.\
observations from $F$.
\end{lemma}

\begin{proof}
When $Y$ is finite almost surely, the identity corresponds to the duality of \citet[Theorem~2(ii)]{hondatakemura2015}
for the variable $1-Y$ with mean threshold zero. For empirical
laws on $[0,\infty)$, \citet[Theorem~4.8]{mingsympol} give the
same duality. We give the argument for the closed mean constraint,
allowing $\E_FY=\infty$. Mixing a law
in $\mathcal C$ with mass $\delta\in(0,1)$ at zero makes its mean
strictly less than one and increases the divergence by at most
$-\log(1-\delta)$.

Write $a_t(y)=1-t+ty$ and $g(t)=\E_F\log a_t(Y)$ for $0<t<1$.
For any $\nu\in\mathcal C$ with finite divergence, Jensen's inequality
under $F$ gives
\[
 g(t)-\KL(F\|\nu)
 =\E_F\log\frac{a_t(Y)}{(dF/d\nu)(Y)}
 \leq\log\int a_t\,d\nu\leq0.
\]
Since $g(t)\geq\log(1-t)$, we have $j(F)\geq0$. If $\E_FY\leq1$,
taking $\nu=F$ proves equality with $j(F)=0$. Otherwise choose $M$
with $\E_F(Y\wedge M)>1$. The function $\E_F\log a_t(Y\wedge M)$
vanishes at zero and has positive right derivative there. Hence
$j(F)>0$. If $j(F)=\infty$, the inequality above proves the identity
and the rate bound is immediate.

Suppose $0<j(F)<\infty$. Taking $t=1/2$ gives
$\E_F\log(1+Y)<\infty$, so $Y$ is finite almost surely. Dominated
convergence gives continuity of $g$ on $[0,1)$ with $g(0)=0$.
As $t\uparrow1$, the positive part of $\log a_t(Y)$ is bounded by
$\log(1+Y)$ and its negative part increases to $\log^-Y$. Thus
$g(1):=\lim_{t\uparrow1}g(t)=\E_F\log Y$, possibly $-\infty$.
The concave function $g$ attains its maximum at some $s\in(0,1]$.
For $0<t<1$,
\[
 g'(t)=\E_F\frac{Y-1}{a_t(Y)},
\]
since the integrand is bounded in absolute value by
$\max\{1/t,1/(1-t)\}$.

If $s<1$, put $d\nu=dF/a_s$. The equation $g'(s)=0$ gives
$\int y\,d\nu=\int d\nu$. Since $\int a_s\,d\nu=1$, both integrals
equal one and $\KL(F\|\nu)=g(s)$.
If $s=1$, then $g(1)>0$ and $F\{0\}=0$. As $t\uparrow1$, the
scores in $g'(t)$ decrease to $1-1/Y$ and are bounded above by two
for $t\geq1/2$. Monotone convergence gives
$g'(1-)=1-\E_F(1/Y)\geq0$, where the inequality follows from
maximality at one. The law
\[
 \nu(dy)=\mathbf 1_{\{y>0\}}\,y^{-1}F(dy)
        +\{1-\E_F(1/Y)\}\delta_0(dy)
\]
has mass and mean one. On the positive half-line $dF/d\nu=y$, so
$\KL(F\|\nu)=g(1)$. This proves the identity.

For $j(F)<\infty$, take the minimizing law $\nu$ constructed above.
Since $U_n$ is valid under $\nu^n$ and $\KL(F\|\nu)=j(F)<\infty$,
the change of measure in the proof of \Cref{thm:segment}, with
$F$ in place of $Q_t$ and $\nu$ in place of $P$, gives the rate
bound \citep{bahadur1967}.
\end{proof}

\begin{proof}[Proof of \Cref{thm:misfit}]
Condition on $\mathcal T$. Let $F$ be the law of $Y=\hat q(X)/p(X)$
for $X\sim H$ and write $g(t)=\E_F\log(1-t+tY)$. For $0<t<1$,
$p_t\geq(1-t)p$ gives
$\KL(h\|p_t)\leq\KL(h\|p)-\log(1-t)<\infty$. Subtracting the two
integrable log density ratios gives
\[
 g(t)=\KL(h\|p)-\KL(h\|p_t).
\]
In particular $\E_F\log(1+Y)=\log 2+g(1/2)<\infty$. The endpoint
argument in \Cref{lem:ratio-bound} gives $g(1)=\E_F\log Y$ and
$g(0)=0$. The same identity holds at one, with $g(1)=-\infty$
when $\KL(h\|\hat q)=\infty$. Thus
$j(F)=J(p)=\KL(h\|p)-\inf_{0\leq t\leq1}\KL(h\|p_t)$.

\Cref{lem:ratio-bound} proves (iii) and gives the upper bound in
(i). For each rational $0<t<1$, \Cref{lem:product-bound} and the
strong law give, almost surely,
\[
 \liminf_n -n^{-1}\log K_n(e(p))
 \geq\lim_n n^{-1}\sum_{i=1}^n\log\{1-t+te_i(p)\}=g(t).
\]
Taking the supremum on the common probability-one event gives
$J(p)$ by continuity. For (ii), the rate of the capped product is
the limit of $[n^{-1}\sum_i\log e_i(p)]_+$. The strong law gives
$[g(1)]_+$ if $g(1)$ is finite. Otherwise apply the strong law to
$\max\{\log e_i(p),-b\}$ for positive integers $b$. The expectations
decrease to $-\infty$, so the rate is zero.
\end{proof}

When $\E_FY>1$, the gain in rate over the product is strict exactly
when $\E_F(1/Y)>1$, with $1/0=\infty$. Indeed, $g$ is then strictly
concave on $(0,1)$ with positive supremum. Its derivative tends to
$1-\E_F(1/Y)$ as $t\uparrow1$. A negative limit places the maximum
in the interior, above both endpoint values. Otherwise the maximum
is at one.

\subsection{Which fitted alternatives can be detected}\label[appendix]{app:detection}

\begin{proof}[Proof of \Cref{prop:detection}]
Write $C_n$ for $K_n$ or $\SymPol_n$ and $p_n$ for the corresponding
supremum. For a fixed fit let $F_p$ be the law of $\hat q(X)/p(X)$
under $H$, so $J(p)=j(F_p)$ in \Cref{lem:ratio-bound}.
If $\E_H(\hat q/p)\leq1$ for some $p$, the ratios at that $p$ are
independent e-variables under $H$. Thus $C_n(e(p))$ is valid
\citep{vlassis,mingsympol}, and $p_n\geq C_n(e(p))$ proves (i).

\emph{Upper bounds on the rate.}
For each $p$, \Cref{lem:ratio-bound} gives
$\limsup_n -n^{-1}\log p_n\leq J(p)$ almost surely. Applying this to
a countable sequence with $J(p)\downarrow J_*$ gives the upper bound
$J_*$ for a fixed fit. The bound is immediate if $J_*=\infty$.

For (ii), fix $\varepsilon>0$ and choose $p\in\Pnull$ and $b$ with
$\KL(h\|p)<b<D_*+\varepsilon$. Conditional on training, $p_n$ is valid
under $p^{\otimes n}$. Changing only the holdout law gives
\[
 H^n\{p_n\leq e^{-n(D_*+\varepsilon)}\}
 \leq H^n\Big\{\sum_{i=1}^n\log\frac{h}{p}(X_i)>nb\Big\}
       +e^{-n(D_*+\varepsilon-b)}.
\]
The right side tends to zero by the law of large numbers and is
independent of the training sample. This proves (ii) for any
conditionally valid $p$-value.

\emph{A lower bound uniform over the null.}
Write $f_t(y)=\log(1-t+ty)$ for $0<t<1$. For both mergers,
\eqref{eq:sympol-product} gives $-\log C_n(e)\geq\sum_i f_t(e_i)$.
This also holds when a ratio is infinite.

Suppose now that the condition in (iii) holds and that $J(p)>c$ for
every $p\in\Pnull$, where $c\geq0$ is finite. For a fixed $p$, we
can choose $t$ so that $\E_H f_t(\hat q/p)>c$. To obtain a bound
uniform over the null, we show that one choice of $t$ suffices on
each member of a finite cover of $\Theta$.

Fix $\theta\in\Theta$ and choose
$p\in\Pnull$ with $a_\theta\leq p$ $H$-almost everywhere. By
monotonicity in the ratio, for some $0<t<1$,
\[
 \E_H f_t(\hat q/a_\theta)\geq\E_H f_t(\hat q/p)>c.
\]
Since $f_t\geq\log(1-t)$, we can cap the first integrand at a finite
$T$ and keep its expectation above $c$.

For a closed ball $B$ about $\theta$ put
$U_B(x)=\max_{\eta\in B}a_\eta(x)$. Compactness and joint upper
semicontinuity ensure that the maximum is attained and that $U_B$
is upper semicontinuous. As the radius decreases to zero,
$U_B\downarrow a_\theta$ pointwise. Hence
\[
 L_B=f_t(\hat q/U_B)\wedge T
 \ \uparrow\ f_t(\hat q/a_\theta)\wedge T .
\]
Bounded convergence gives a ball of positive radius with
$\E_H L_B>c$. For every $\eta\in B$ we have
$f_t(\hat q/a_\eta)\geq L_B$ pointwise.

Finitely many such ball interiors cover $\Theta$. Index the
corresponding functions, parameters and caps by $L_j,t_j,T_j$.
Each null density equals $a_\eta$ for some $\eta$ in one of these
balls. Applying the product bound with the corresponding $t_j$
gives, almost surely,
\[
 -n^{-1}\log p_n\geq\min_j n^{-1}\sum_{i=1}^n L_j(X_i)
 \longrightarrow\min_j\E_H L_j>c .
\]
The convergence follows from the strong law for finitely many
bounded functions. Taking countably many $c\uparrow J_*$ gives the
lower bound for $J_*>0$, including $J_*=\infty$. For $J_*=0$ it is
immediate. If every ratio has mean greater than one under $H$,
\Cref{lem:ratio-bound} gives $J(p)>0$ for every $p$. The construction
at $c=0$ then gives $J_*\geq\min_j\E_H L_j>0$. Conversely, one
ratio with mean at most one gives $J_*=0$.

\emph{A consistent fit.}
First take $\hat q=h$. If $\KL(h\|p)<\infty$, then
\[
 \E_H f_t(h/p)=\KL(h\|p)-\KL\{h\|(1-t)p+th\},
 \qquad 0\leq\KL\{h\|(1-t)p+th\}\leq-\log t .
\]
If $\KL(h\|p)=\infty$, the inequality
$f_t(h/p)\geq\log t+\log(h/p)$ gives infinite expectation.
Thus $J(p)=\KL(h\|p)$ and $J_*=D_*$. By Cauchy--Schwarz,
$\E_H(h/p)=\int h^2/p\,d\mu\geq1$, with equality only for $p=h$
almost everywhere. The positivity criterion just proved gives the
claim about $D_*=0$.

Now fix $0<c<c'<D_*$ with $c'$ finite. Use the cover constructed for
$\hat q=h$ at level $c'$. For $0<\delta<c'-c$ put
$B_n=\{x:\hat q_n(x)<e^{-\delta}h(x)\}$. Then
\[
 H(B_n)\leq\frac{\|\hat q_n-h\|_{L^1(\mu)}}{1-e^{-\delta}}
 \longrightarrow0
\]
in training probability. By independence, the fraction of holdout
observations in $B_n$ has conditional mean $H(B_n)$. Since this
mean is bounded by one, the fraction tends to zero in joint
probability. For $p$ in ball $j$, off $B_n$ we have
$f_{t_j}(\hat q_n/p)\geq f_{t_j}(h/p)-\delta\geq L_j-\delta$.
On $B_n$ the same score is at least $\log(1-t_j)$. Consequently,
with $M=\max_j\{T_j-\log(1-t_j)\}$,
\[
 -n^{-1}\log p_n\geq\min_j n^{-1}\sum_iL_j(X_i)-\delta
                -M n^{-1}\sum_i\mathbf 1_{B_n}(X_i).
\]
The right side exceeds $c$ with probability tending to one. This
holds for every finite $0<c<D_*$, including when $D_*=\infty$.
The lower bound is immediate when $D_*=0$. Together with (ii) this
proves convergence to $D_*$ in joint probability.
\end{proof}

\emph{Computations for \Cref{ex:two-nulls}.}
Extend the two Bernoulli densities by zero off $\{0,1\}$ and use
counting measure on these two points. The parameter space is finite.
At success probability $\pi$ the mean ratio is
$0.6\rho/\pi+0.4(1-\rho)/(1-\pi)$, giving the stated criterion.
For $\rho=0.75$ the segment from $p_{0.5}$ to $\hat q$ contains $h$
at $t=0.4$, so $J(p_{0.5})=\KL(h\|p_{0.5})=D_*$. At the other null,
\[
 J(p_{0.8})\geq \E_H\log(\hat q/p_{0.8})
 =\tfrac15\log\{(15/16)^3(5/4)^2\}
 >\tfrac15\log\{(6/5)^3(4/5)^2\}=D_* .
\]
Thus $J_*=D_*$. The split test has rate $[D_*-\KL(h\|\hat q)]_+=0$,
since $\KL(h\|\hat q)=0.6\log0.8+0.4\log1.6>D_*$.
At $n=200$, evaluating both nulls for each success count gives the
rejection regions $113$--$145$ for Gaffke, $118$--$144$ for SymPol
and $129$--$144$ for the split test. Their probabilities under
$\operatorname{Bin}(200,0.6)$ give the reported powers.
For $\rho=0.9$, the mean ratio at $p_{0.8}$ is $7/8$ and (i) applies.

\subsection{Compactness for Gaussian mixtures and log-concave densities}\label[appendix]{app:detection-classes}

We verify the condition of \Cref{prop:detection}(iii) for
$\mathcal M_k$ and $\mathcal L_d$. In both cases we enlarge the
parameter space to make it compact. The additional functions
$a_\theta$ need not be densities, but each must be bounded above
$H$-almost everywhere by a null density. Since $H$ has a Lebesgue
density, it suffices to prove this Lebesgue-almost everywhere.

\emph{Gaussian mixtures.}
Let $\Theta$ be the product of the closed weight simplex,
$[-\infty,\infty]^k$ for the means and $[0,\infty]^k$ for the
scales. This is a compact metric space. At $\theta=(\pi,\mu,s)$
sum the terms $\pi_j\phi_{\mu_j,s_j}$ with finite means and
$0<s_j<\infty$. Define $a_\theta$ to be this sum except that
$a_\theta(\mu_j)=\infty$ at each finite mean with $s_j=0$, even
if $\pi_j=0$. This gives the original mixture at every ordinary
parameter.

To check joint upper semicontinuity, let both the parameter and
the evaluation point converge. A component with finite limiting
mean and positive finite limiting scale is continuous. If the mean
escapes to infinity, the contribution vanishes since
$\sup_{s>0}\phi_{\mu,s}(x)=\phi(1)/|x-\mu|$ for $x\ne\mu$.
A scale tending to infinity gives the bound $\phi(0)/s\to0$.
For a scale tending to zero and a point at distance at least
$\delta>0$ from the mean, the bound $\phi(\delta/s)/s$ tends to
zero. At the limiting center the assigned value $\infty$ suffices.
Away from at most $k$ centers, $a_\theta$ is therefore a sum of
Gaussian components of total mass $w\leq1$. Dividing this sum by
$w$ gives a dominating member of $\mathcal M_k$ if $w>0$. If $w=0$,
any member suffices.

\emph{Log-concave densities.}
For $p\in\mathcal L_d$ consider the closed convex hypograph
$C_p=\{(x,s):s\leq\log p(x)\}$ and its truncated distance function
\[
 u_p(z)=\min\{1,\operatorname{dist}(z,C_p)\},\qquad z\in\mathbb R^{d+1}.
\]
Let $\Theta$ be the closure of these functions for uniform convergence
on compact sets. This topology is metrized by
$\sum_{m\geq1}2^{-m}\sup_{\|z\|\leq m}|u(z)-v(z)|$ on functions
with values in $[0,1]$. Since the functions are $1$-Lipschitz,
Arzel\`a--Ascoli on successive closed balls and a diagonal argument
give compactness.

Fix $u\in\Theta$ and take $u_{p_j}\to u$. Put $C=\{u=0\}$ and
$C_j=C_{p_j}$. Each $z\in C$ is the limit of points $z_j\in C_j$,
since $u_{p_j}(z)\to0$. Conversely, if $z_j\in C_j$ and $z_j\to z$,
local uniform convergence gives $u(z)=0$. Approximating two points
of $C$ in this way and taking their convex combinations shows that
$C$ is convex. The same argument with downward vertical translates
shows that $C$ is closed downward. Define
\[
 a_u(x)=\sup\{e^s:(x,s)\in C\},\qquad \sup\varnothing=0 .
\]
Then $a_{u_p}=p$. Since $C$ is closed and downward closed,
$a_u(x)\geq b$ for $b>0$ exactly when $u(x,\log b)=0$.
Evaluation is jointly continuous in $(u,x)$ at fixed $b$, so
$a_u$ is jointly upper semicontinuous.

To control its mass, fix an interior point $z$ of $C$. Choose a
simplex in $C$ containing $z$ in its interior. Approximate each
vertex by points in $C_j$. For large $j$ the new simplex still
contains $z$, so $z\in C_j$ by convexity. Every point outside $C$
eventually lies outside $C_j$ since $u$ is positive there.
The boundary of a convex set is Lebesgue-null, including when
the set has empty interior. Thus $\mathbf 1_{C_j}\to\mathbf 1_C$
almost everywhere. By Fatou's lemma,
\[
 w:=\int a_u(x)\,dx
 =\iint\mathbf 1_C(x,s)e^s\,ds\,dx
 \leq\liminf_j\iint\mathbf 1_{C_j}(x,s)e^s\,ds\,dx=1 .
\]

If $w=0$, any member of $\mathcal L_d$ dominates $a_u$ almost
everywhere. If $w>0$, the set $\{a_u>0\}$ has positive measure.
An infinite value at $x_0$ would put $(x_0,s)$ in $C$ for every
$s$. Taking midpoints with points of $C$ above each $x$ with
$a_u(x)>0$ would give $a_u((x_0+x)/2)=\infty$ on a set of positive
measure, contradicting $w\leq1$. Thus $a_u$ is finite. Convexity
of $C$ gives log-concavity of $a_u$, and $a_u/w$ is a member of
$\mathcal L_d$ dominating $a_u$.

\subsection{Rates for SymPol universal inference}\label[appendix]{app:sympol-rate}

For $e\in[0,\infty)^n$, \citet[Theorem~2.3]{minggaffke} and
\citet[Theorem~3.3]{mingsympol} give
\begin{equation}\label{eq:sympol-product}
 K_n(e)\leq\SymPol_n(e)\leq
 \Big\{\max_{0\leq t\leq1}\prod_{i=1}^n(1-t+te_i)\Big\}^{-1}.
\end{equation}
Under the assumptions of \Cref{thm:misfit}(i), the first
inequality bounds the rate of SymPol from above by $J(p)$.
The second gives the matching lower bound by the same
strong law argument as in \Cref{app:fixed-null-misfit}.

\citet{mingsympol} introduced SymPol and applied it to inference
on bounded means. For exponentially decreasing tail levels,
\citet[Theorem~5.4]{minggaffke} showed that the Gaffke and SymPol
confidence intervals have the same limiting endpoints.
If $Y=\hat q(X)/p(X)$ is bounded by $M>1$, their one-sided tests
of $\E(Y/M)\leq1/M$ use precisely the ratio $(Y/M)/(1/M)=Y$.

In universal inference, the ratios may be unbounded and the null
composite. The proof of \Cref{prop:detection} in \Cref{app:detection}
applies to both mergers. Under the conditions of part (iii), both
attain $J_*$ almost surely for a fixed fit and $D_*$ in joint
probability for an $L^1$-consistent fit.

\section{Computation of the Gaffke and SymPol \texorpdfstring{$p$}{p}-values}\label[appendix]{app:comp-proofs}

\subsection{Concavity and a bound on the null supremum}\label[appendix]{app:comp-concavity}

\begin{proof}[Proof of \Cref{prop:comp-concavity}]
The vector $(D_1,\ldots,D_n)$ is uniform on the simplex
$S=\{d\in[0,\infty)^n:\sum_i d_i\leq1\}$. Fix $y\in\mathbb R^n$
and put $t=1/\max\{1,q_1e^{-y_1},\ldots,q_ne^{-y_n}\}$. Every point
of $tS$ satisfies $\sum_i q_i e^{-y_i}d_i\leq1$, so
$t^n\leq e^{F(y)}\leq1$. Thus $F$ is finite. Increasing any $y_i$
enlarges the event defining $e^{F(y)}$, so $F$ is nondecreasing in
each coordinate.

To prove concavity, substitute $d_i=e^{z_i}$ in the simplex integral to obtain
\[
 e^{F(y)}=n!\int_{\mathbb R^n} e^{\sum_i z_i}
 \mathbf{1}\!\left\{\sum_i e^{z_i}\leq1,\quad
                     \sum_i q_i e^{z_i-y_i}\leq1\right\}\,dz.
\]
The two sums in the indicator are convex in $(z,y)$, so their common
sublevel set is convex. The integrand is therefore jointly log-concave.
By Pr\'ekopa's theorem \citep[Theorem~6]{prekopa}, integration over $z$
preserves log-concavity, which proves that $F$ is concave. If each
$\log p_\theta(x_i)$ is concave in $\theta$, coordinatewise
monotonicity and concavity of $F$ give concavity of $F(y(p_\theta))$.

Finally, let $w$ be a supergradient at $y(f)$. Increasing coordinate
$i$ by $s>0$ increases $F$ by at least zero and at most $sw_i$,
so $w_i\geq0$. For every $p\in\Pnull$, the supergradient inequality gives
\[
 F(y(p))-\log L
 \leq w^\top(y(p)-y(f))
 =\sum_{i=1}^n w_i\log\frac{p(x_i)}{f(x_i)}
 \leq b.
\]
Taking the supremum over $p$ gives $\pG\leq L e^b$. The bound
$\pG\leq1$ and the choice $p=f$ give \eqref{eq:comp-bound}.
\end{proof}

\subsection{Evaluating the merger and its derivatives}\label[appendix]{app:recursion}

We compute $K_n$ by a recursion for the volume cut from a simplex by
a half-space \citep{varsi1973}. We adjoin a zero to the ratios and
discard those equal to one, since their coefficients in the
exponential representation vanish. We order the remaining values
as $\kappa_1\leq\cdots\leq\kappa_m$. For independent standard
exponential variables $Z_i$, let
\[
 P_{ij}=\mathbb P\Big\{\sum_{r=i}^j(\kappa_r-1)Z_r\leq0\Big\}.
\]
The exponential representation of the Dirichlet weights gives
$K_n(e)=P_{1m}$. If $\kappa_j<1$ then $P_{ij}=1$, and if
$\kappa_i>1$ then $P_{ij}=0$. Otherwise
\begin{equation}\label{eq:merger-recurrence}
 P_{ij}=v_{ij}P_{i,j-1}+(1-v_{ij})P_{i+1,j},
 \qquad v_{ij}=\frac{1-\kappa_i}{\kappa_j-\kappa_i}.
\end{equation}
Indeed, $(\kappa_j-1)Z_j$ is smaller than $(1-\kappa_i)Z_i$ with
probability $v_{ij}$. Subtracting the smaller quantity from both
sides of the comparison removes that term. By memorylessness the
remaining waiting time has its original distribution. The recursion
uses $O(n^2)$ operations and only the preceding diagonal for the value.

To compute the weights in \Cref{prop:comp-concavity}, we first
suppose that the ratios are positive and differ from one.
We differentiate \eqref{eq:merger-recurrence} in reverse order.
Ties cause no difficulty since the recursion only requires the
values below one to precede those above one. Write
$r_{ij}=\partial K_n/\partial P_{ij}$. We start with $r_{1m}=1$
and all other entries zero. Whenever $\kappa_i<1<\kappa_j$, we add
$v_{ij}r_{ij}$ to $r_{i,j-1}$ and $(1-v_{ij})r_{ij}$ to $r_{i+1,j}$.
The same step adds to the pair of derivatives with respect to
$(\kappa_i,\kappa_j)$ the vector
\[
 -\frac{r_{ij}(P_{i,j-1}-P_{i+1,j})}{\kappa_j-\kappa_i}
 \big(1-v_{ij},v_{ij}\big).
\]
Undoing the sort and using $e_i=q_i e^{-y_i}$ gives the weights
$w_i=-e_i(\partial K_n/\partial e_i)/K_n$ in $O(n^2)$ operations. If all ratios are at most one,
the zero vector is a supergradient. If all are at least one, the
product bound is tight and the vector of ones is a supergradient.
In the remaining case with some ratios equal to one, take a limit
of gradients as these ratios approach one from below. With this
ordering every denominator in \eqref{eq:merger-recurrence} stays
bounded away from zero. The supergradient inequality passes to the
limit by continuity of $F$.

\subsection{Gaussian mixture order}\label[appendix]{app:mixtures}

\begin{proof}[Proof of \Cref{prop:comp-spikes}]
\emph{Split likelihood ratio.} For $k\ge2$, fix a holdout site $x_j$, a Gaussian component with positive scale, and a second component with weight $w\in(0,1)$, mean $x_j$ and scale $s$. As $s\downarrow0$, the null density at $x_j$ is at least $w/(s\sqrt{2\pi})\to\infty$, while the first component keeps the density at the other sites bounded below by a positive constant. The null likelihood of the holdout is therefore unbounded, every split e-value is zero, and $\pUI=1$.

\emph{Gaffke.} The bound is immediate if $c=1$. Otherwise fix
$f=\sum_j\pi_j\phi_{\mu_j,s_j}\in\mathcal M_k$ and assign each of
the $N$ separated sites to a component with the largest density there.
This density is at least $f(x_i)$. Since $N>k$, at most $k-1$ sites
are alone in their group. Let $I$ index the sites in groups of size
at least two, so $m=|I|\geq N-k+1$.

For two sites in the same group at distance $2d\geq2r$, their
common component $g=\phi_{\mu,s}$ satisfies
\[
 g(x)g(x')\leq\{s^{-1}\phi(d/s)\}^2\leq\{\phi(1)/r\}^2.
\]
The product is largest when $\mu$ is the midpoint, and $u\phi(u)$
is maximal at $u=1$ for $u>0$. In a group of size $b\geq2$, each
site occurs in $b-1$ pairs. Multiplying the inequalities and taking
the $(b-1)$st root bounds the product of the $b$ densities by
$\{\phi(1)/r\}^b$. It follows that
$\prod_{i\in I}e_i\geq\{ar/\phi(1)\}^m=c^{-m}$.

Dropping the other ratios gives $K_n(e)\leq\mathbb P(Z\in E)$,
where $Z=(D_i)_{i\in I}$ and
$E=\{z\geq0:\sum_{i\in I}e_i z_i\leq1\}$. Compare $E$ with
$A=\{z\geq0:\sum_i z_i\leq c\}$. We have
\[
 \operatorname{vol}(E)=\frac{1}{m!\prod_{i\in I}e_i}
 \leq\frac{c^m}{m!}=\operatorname{vol}(A).
\]
The density of $Z$ is proportional to $(1-\sum_i z_i)^{n-m}$ on
the simplex and zero outside. It is at least as large on
$A\setminus E$ as on $E\setminus A$, and the former set has at
least as much volume. Hence
\[
 K_n(e)\leq\mathbb P(Z\in A)
 =\mathbb P\{\operatorname{Beta}(m,n+1-m)\leq c\}.
\]
This probability decreases with $m$, since the sum of the first
$m$ Dirichlet weights increases with $m$. Taking $m=N-k+1$ gives
a bound independent of $f$.
\end{proof}

\begin{proof}[Proof of \Cref{prop:comp-cover}]
\emph{Validity of the box bound.} Projecting a mean onto $I$ weakly increases its density at every holdout site. All distances are then at most $R$, so reducing a scale above $R$ to $R$ has the same effect. Gaffke's merger is nonincreasing in the ratios, so these restrictions preserve the supremum.

Write $B=W\times M_1\times M_2\times S_1\times S_2$ for the intervals of the weight, the means and the scales.
Let $d_{ij}=\operatorname{dist}(x_i,M_j)$ and let $s_{ij}$ be the point of $S_j$ closest to $d_{ij}$.
Maximizing $\phi_{\mu,s}(x_i)$ first over $\mu\in M_j$ and then over $s\in S_j$, $s>0$, gives $h_{ij}=\phi_{0,s_{ij}}(d_{ij})$ if $s_{ij}>0$ and $h_{ij}=+\infty$ if $s_{ij}=0$. The two components have separate parameters and the weight enters linearly, so
\[
 v_i(B)=\max_{w\in\{\min W,\max W\}}\{wh_{i1}+(1-w)h_{i2}\},\qquad0\cdot\infty=0.
\]
Since every null density with parameters in $B$ is at most $v_i(B)$ at $x_i$, monotonicity of $K_n$ gives the bound on each box, hence on the cover.

\emph{Convergence.}
Write $U_l$ for the bound from the $l$th cover. Along a subsequence
attaining $\limsup_l U_l$, choose a maximizing box $B_l$ from each
cover. By compactness and the vanishing diameters, we may pass to a
further subsequence along which all points in $B_l$ approach the
same parameter $(\pi^*,\mu^*,s^*)$.

Let $I_0$ index the sites $x_i=\mu_j^*$ for some $j$ with $s_j^*=0$.
For $i\notin I_0$, the contributions of components with positive
limiting scales are continuous at the limit. The others vanish
uniformly over $B_l$ since their means stay a positive distance
from $x_i$. Thus
\[
 v_i(B_l)\longrightarrow v_i^*
 :=\sum_{j:s_j^*>0}\pi_j^*\phi_{\mu_j^*,s_j^*}(x_i),
 \qquad i\notin I_0 .
\]
For $i\in I_0$ we need no convergence of $v_i(B_l)$. Set
$v_i^*=\infty$ there and replace the corresponding box ratios by
zero. This can only increase the merger. The modified ratios now
converge to $q_i/v_i^*$ at all sites, with $q_i/0=\infty$.

The merger is continuous at finite ratios because the boundary
of the defining half-space has simplex measure zero. If a ratio
tends to infinity, the merger is at most
$\mathbb P(D_i\leq1/e_i)\to0$. Hence
$\limsup_l U_l\leq K_n((q_i/v_i^*)_i)$.
To attain this last value in the limit with a single sequence of
mixtures, keep the limiting means and positive scales, replace each
zero scale by $t^2$ and take weights $(1-t)\pi_j^*+t/2$.
Even a component of limiting weight zero then contributes at least
$\phi(0)/(2t)$ at its center and vanishes away from it as
$t\downarrow0$. The densities converge to $v_i^*$ at every site,
so $K_n((q_i/v_i^*)_i)\leq\pG$. Since $U_l\geq\pG$ for every
cover, this proves convergence.
\end{proof}

\subsection{The log-concave null}\label[appendix]{app:comp-tent}

\begin{proof}[Proof of \Cref{prop:comp-tent}]
The tent has the barycentric representation
\[
 h_y(x)=\max\left\{\sum_i\lambda_i y_i:
    \lambda_i\geq0,\quad\sum_i\lambda_i=1,\quad
    \sum_i\lambda_i x_i=x\right\},\qquad x\in C_x .
\]
Candidates vanishing at a site have merger zero since $q_i>0$. For each remaining candidate take $y_i=\log p(x_i)$.
Concavity of $\log p$ gives $h_y\leq\log p$ on $C_x$ with equality at the sites, so $Z(y)\leq1$.
Conversely, for any feasible $y$ the full-dimensional hull gives $Z(y)>0$.
The log-concave density $\exp(h_y)/Z(y)$ on $C_x$ has log density at least $y_i$ at each site.
Coordinatewise monotonicity of $F$ proves \eqref{eq:comp-tent}.

For $0<s<1$, the barycentric formula gives the pointwise inequality
$h_{(1-s)y+sz}\leq(1-s)h_y+s h_z$ because the maximum of a weighted sum is at most the weighted sum of the maxima.
H\"older's inequality with conjugate exponents $1/(1-s)$ and $1/s$ now gives
\[
 Z((1-s)y+sz)
 \leq\int_{C_x} e^{(1-s)h_y(x)}e^{s h_z(x)}\,dx
 \leq Z(y)^{1-s} Z(z)^s .
\]
Taking logarithms proves convexity of $\log Z$.
If $C_x$ is lower-dimensional, a Gaussian density with fixed
variance along its affine span and vanishing variance orthogonal to
it tends to infinity at every site. All ratios then fall below one,
so $\pG=1$.
\end{proof}

\emph{Fitted zeros.} The assumption $q_i>0$ can be dropped. Let $I=\{i:q_i>0\}$ be the active sites. For $i\notin I$, the ratio $q_i/p(x_i)$ is zero for every candidate $p$, with the convention $0/0=0$, so these sites contribute nothing to the weighted sum in $K_n$ and their null values do not enter the objective. We keep all $n+1$ Dirichlet weights and restrict only the tent to the active sites. Build the tent $h_y$ from $(x_i,y_i)_{i\in I}$ on the hull $C_I$ of the active sites, and let $Z(y)$ be the mass of $\exp h_y$ on $C_I$. If $C_I$ has positive $d$-dimensional volume, \eqref{eq:comp-tent} holds with $y\in\mathbb R^I$ and $F(y)=\log K_n\big((q_ie^{-y_i})_{i\in I},0_{I^c}\big)$. Candidates vanishing at an active site still have merger zero. If $C_I$ is lower-dimensional, a Gaussian concentrated along its affine span makes every active ratio smaller than one, so $\pG=1$, and the same holds if $I$ is empty. This covers fitted densities with zeros, such as histograms and compactly supported kernels.

\subsection{Computing the univariate bound}\label[appendix]{app:shape-implementation}

In one dimension, write $s_1<\cdots<s_J$ for the
$J\geq2$ distinct sites among the $n$ observations. Let $\phi_h$
interpolate the site heights $h_j$ linearly, and let $F_s(h)$ equal
$F$ evaluated with each height repeated at all observations at its site.
Write $Ah\leq0$ for decreasing adjacent slopes and
$z(h)=\log\int_{s_1}^{s_J}e^{\phi_h(x)}\,dx$. On $Ah\leq0$ the
interpolant is the tent. Thus one may optimize on
$\{h:Ah\leq0,\ z(h)\leq0\}$, with $z$ differentiable and convex on
$\mathbb R^J$.

A normalized feasible tent gives a lower bound on $\pG$. To
certify rejection, we need an upper bound valid for every feasible
tent. We obtain one from tangent planes to $F_s$ and $z$.
For trial site heights $y$, let $w$ be a supergradient of $F_s$ at $y$
obtained by summing observation weights within each site.
Write $u=\nabla z(y)$ and $W=\sum_i w_i$. Suppose for the moment
$\|h\|_\infty\leq R_0$. For every feasible $h$ and nonnegative
multiplier vector $\lambda$, using $u^\top(h-y)\leq-z(y)$ and
$\lambda^\top Ah\leq0$ gives
\[
 F_s(h)\leq F_s(y)-(w-Wu)^\top y-Wz(y)
          +R_0\|w-Wu-A^\top\lambda\|_1 .
\]
For a global bound fix $0<\beta<1$. If $e^{F_s(h)}\geq\beta$, then
for any observation $x_i=s_j$ the merger event requires
$D_i\leq e^{h_j}/q_i$. Since $D_i\sim\operatorname{Beta}(1,n)$,
$\beta\leq n e^{h_j}/q_i$. Hence $\min_j h_j\geq
l:=\min_i\log(q_i\beta/n)$. On the image of $[s_1,s_J]$ under
dilation by one half about a highest site, concavity gives
$\phi_h\geq(\max_j h_j+l)/2$. The mass of $\exp\phi_h$ is at most one, so
$\max_j h_j\leq 2\log(2/(s_J-s_1))-l$.
These two bounds supply $R_0$. Taking the maximum of $\beta$ and the
exponential of the tangent bound, capped at one, covers all feasible
heights. In finite precision, the upper bound requires outward
rounding of these quantities, including the evaluated merger and
its supporting plane.

The same computation applies to a projection chosen on the training
sample. Conditional on training, the projected holdout density is
log-concave under the null \citep{dunnshape}.

\subsection{Computing the SymPol supremum}\label[appendix]{app:sympol-computation}

As in \Cref{sec:comp-bounds}, let $0<q_i<\infty$ and
$e_i=q_i e^{-y_i}$. For $k\geq1$, the subset mean $A_k(e)$
is an average of terms of the form
$\exp\{\sum_{i\in J}(\log q_i-y_i)\}$ over subsets $J$ of size
$k$. Thus $\log A_k(e)$ is convex in $y$ by convexity of
log-sum-exp. This also holds for $k=0$, since $\log A_0(e)=0$.
Consequently,
\[
 F_{\mathrm{SP}}(y)=\log\SymPol_n(e)=-\max_{0\leq k\leq n}\log A_k(e)
\]
is finite and concave. Increasing any $y_i$ can only decrease
the subset means, so $F_{\mathrm{SP}}$ is nondecreasing in each
coordinate. Its supergradients therefore have nonnegative
coordinates. As in \Cref{prop:comp-concavity}, the supergradient
inequality gives \eqref{eq:comp-bound} with
$L=\exp F_{\mathrm{SP}}(y(f))$ and $\pSP$ in place of $\pG$.

For mixtures of at most two Gaussians, the bound and convergence in
\Cref{prop:comp-cover} also hold with $\SymPol_n$ in place of
$K_n$. Indeed, $\SymPol_n$ is continuous at finite ratios,
nonincreasing in each ratio and tends to zero if any ratio
tends to infinity, since $\SymPol_n(e)\leq1/A_1(e)\leq n/e_i$
for $e_i>0$. The bound for separated observations in
\Cref{prop:comp-spikes}, however, need not hold for SymPol.
In \Cref{ex:three-centers}, it gives $\pG<0.047$ on a holdout
of three observations, whereas $\pSP>0.051$.

For log-concave densities, the same argument as in
\Cref{app:comp-tent} gives \eqref{eq:comp-tent} with
$F_{\mathrm{SP}}$ and $\pSP$ in place of $F$ and $\pG$.
To compute an upper bound, we use the fact that for any
probability vector $\rho=(\rho_0,\ldots,\rho_n)$,
\[
 F_{\mathrm{SP}}(y)\leq-\log\sum_{k=0}^n\rho_k A_k(e).
\]
The right side is concave in $y$. We use its tangent in
\Cref{app:shape-implementation} and evaluate $\SymPol_n$ itself
at a feasible tent for the lower bound. The same bounds on the
heights apply since $\SymPol_n(e)\leq n/e_i$.

\section{Numerical details}\label[appendix]{app:numerical}

We compare Gaffke and SymPol on the same splits and with the
same fitted densities as in \Cref{sec:simulations}. By
\Cref{prop:chain}, the gain in power is the probability that
Gaffke rejects and SymPol does not. We need to bound $\pSP$
only when Gaffke rejects and split universal inference does not.

\subsection{Testing the order of a Gaussian mixture}\label[appendix]{app:mixture-order-details}

\begin{table}[!htbp]
\centering
\small
\begin{tabular}{@{}lrrr@{}}
\toprule
Null law & Weights & Means & Standard deviations \\
\midrule
One normal & $1$ & $0$ & $0.8$ \\
Separated components & $(0.5,0.5)$ & $(-3.6,4.4)$ & $(0.8,0.8)$ \\
Narrow component & $(0.85,0.15)$ & $(-0.5,2)$ & $(0.8,0.04)$ \\
Close components & $(0.5,0.5)$ & $(0,1)$ & $(0.8,0.8)$ \\
Unequal weights & $(0.95,0.05)$ & $(-3.6,4.4)$ & $(0.8,0.8)$ \\
\addlinespace
Rare wide component, common mean & $(0.98,0.02)$ & $(0,0)$ & $(0.8,3)$ \\
Rare wide component, distinct means & $(0.95,0.05)$ & $(-3.6,4.4)$ & $(0.8,3)$ \\
\bottomrule
\end{tabular}
\caption{Null laws in $\mathcal M_2$ used to assess the size of the tests of Gaussian mixture order, given by their weights, means and standard deviations. Each law supplied 1,000 datasets at each sample size.}
\label{tab:mixture-null-design}
\end{table}

For each of the first five null laws in \Cref{tab:mixture-null-design}
and each of the five sample sizes, we tested whether the rejection
probability exceeded $5\%$ for the penalized bootstrap and the EM
test. For the EM test, we used our implementation of the equations
of \citet{chen2012order} in this comparison and the authors' package
\texttt{MixtureInf2.0} in \Cref{tab:mixture-size}.

We applied Holm's correction to the 50 one-sided binomial tests.
We included the last two null laws because at least one adjusted
$p$-value was at most $0.05$.
Under the null with a narrow component at $N=20$, the penalized
bootstrap rejected on 75 of the 1,000 datasets, giving an adjusted
$p$-value of $0.0165$.

At $N=132$, Gaffke rejected on one of 1,000 datasets under the
narrow-component null. Its only open decision under the seven null
laws occurred at the same sample size under the null with a rare
wide component and a common mean.

\emph{Smoothed likelihoods.}
For a Gaussian kernel of standard deviation $b>0$, write
$f_b=f*\phi_{0,b}$. Following \citet[Section~5]{wrb}, replace the
ratio $\hat q(x)/p(x)$ by
\[
 e_b(x,p)=\exp\left\{\int\phi_{x,b}(y)
                    \log\frac{\hat q_b(y)}{p_b(y)}\,dy\right\}.
\]
Convolution bounds each smoothed density by $\phi(0)/b$, even as
a component collapses. Conditional on training, $\hat q$ and $b$
are fixed. If $X\sim p$ and $Y=X+bZ$ for an independent standard
normal $Z$, then $Y$ has density $p_b$. Conditional Jensen's inequality gives
\[
 \E_p e_b(X,p)
 \leq\E_p\!\left[\E\!\left\{\frac{\hat q_b(Y)}{p_b(Y)}
                                \,\middle|\,X\right\}\right]=1 .
\]
Each factor depends on its own holdout observation, so the factors
remain independent. This proves validity under the original null
for both the product and Gaffke's merger.

The Gaussian kernel density estimate maximizes the leave-one-out
training likelihood over bandwidths of $0.0625$, $0.125$, $0.25$,
$0.5$, $0.75$, $1$ or $1.5$ times the training standard deviation.
We choose $b$ separately. We split the training half again, fit the
kernel estimate and a two-normal pilot on the first part and maximize
the mean log smoothed ratio on the second. The candidates for $b$
are $0.25$, $0.5$ and $1$ times the outer training standard deviation.
For the pilot we bound the component standard deviations below by
$0.05$ times the standard deviation of the first part. The null
optimization on the holdout leaves the variances unrestricted.
We use 16-point Gaussian quadrature for this choice and refit the
kernel estimate on the full training half. Smoothed subsampled
universal inference repeats the choice on each of its 100 splits.

\emph{Penalized bootstrap.}
For $k=2,3$, we run EM from several starting values and retain
the fit $\hat\theta_k$ with the largest value of
\[
 \ell_N^{\mathrm{pen}}(\theta)=\sum_{i=1}^N\log f_\theta(X_i)-\frac1{\sqrt N}\sum_{j=1}^k\Big(\frac{\hat s^2}{s_j^2}+\log\frac{s_j^2}{\hat s^2}-1\Big),
\]
where $\hat s^2=N^{-1}\sum_i(X_i-\bar X)^2$. The coefficient
$N^{-1/2}$ is that of \citet{kasaharashimotsu}, who evaluate the
unpenalized likelihood at the penalized estimates. We use the
penalized statistic
$T=2[\ell_N^{\mathrm{pen}}(\hat\theta_3)-
\ell_N^{\mathrm{pen}}(\hat\theta_2)]_+$.
We draw 199 samples of size $N$ from the fitted two-component null
and refit both orders on each. The bootstrap $p$-value is
$(1+\sum_{j=1}^{199}\mathbf 1\{T_j^*\geq T\})/200$.

\emph{EM test.}
The EM test of \citet{chen2012order} uses two null components and three EM iterations, and compares its statistic with the upper tail of the $\chi^2_4$ distribution. We use version 1.1.4 of the authors' package \texttt{MixtureInf2.0} \citep{mixtureinf2}, with its default settings, and call it as \texttt{emtest.norm(x, m0=2L, rformat=TRUE)}, which returns the statistic and $p$-value without rounding.

Under the null with a rare wide component and distinct means,
\texttt{MixtureInf2.0} returned no decision on three datasets at
$N=80$ and one at $N=132$. Counting these as rejections would
not change the maximum rejection rate across the seven null laws
at either sample size.

Under the null with a narrow component, our implementation of the published equations rejects on 52.8\%, 51.2\%, 48.8\%, 40.4\% and 18.9\% of the datasets for $N=20$, $30$, $50$, $80$ and $132$, against 67.5\%, 70.9\%, 86.5\%, 97.4\% and 99.8\% for \texttt{MixtureInf2.0}. Among other differences, our implementation penalizes the null variances with coefficient $1/N$, whereas the package uses $1/\sqrt N$. This difference may contribute to the gap between the two series, but we have not established that it explains it fully.

\begin{figure}[!htbp]
\centering
\includegraphics[width=\linewidth]{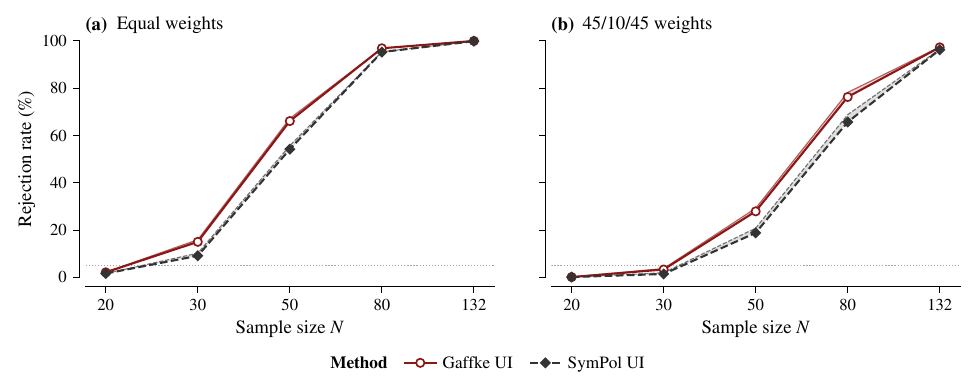}
\caption{Power of Gaffke and SymPol universal inference (UI) for
testing at most two Gaussian components against three at level
5\% (dotted line). The components have means $1.5\times(-3.6,0,4.4)$,
common standard deviation $0.8$ and equal weights in (a) or weights
$(0.45,0.10,0.45)$ in (b). Both tests use the same half-split and
Gaussian kernel estimate on each of 1,000 datasets per sample size
and weight configuration. Markers show verified rejection rates.
The upper edge of each band counts all open decisions for that
method as rejections.}
\label{fig:mixture-sympol}
\end{figure}

\emph{Comparison with SymPol.}
We bound $\pSP$ by a finite cover as in \Cref{app:sympol-computation},
allowing Gaffke and SymPol the same number of boxes.
With equal weights and $N=50$ (\Cref{fig:mixture-sympol}(a)),
we verify 661 Gaffke and 542 SymPol rejections on 1,000 datasets.
Of the 119 remaining Gaffke rejections, SymPol does not reject
on 105 and its decision remains open on 14. The difference in
rejection rates on these datasets is therefore at least 10.5
percentage points. At $N=80$, the corresponding lower bound is
1.5 percentage points with equal weights and 7.5 with unequal
weights (\Cref{fig:mixture-sympol}).

\subsection{The effect of smoothing}\label[appendix]{app:mixture-comparison}

\Cref{tab:merger-comparison} compares the tests on the datasets
used for $N=50$ and $N=80$ in \Cref{fig:mixture-power}(a).
We use the same split and kernel estimate for the three single-split
tests. At $N=50$, none of the smoothed tests rejects. At $N=80$,
smoothing lowers the rejection rate of Gaffke universal inference
from $96.9\%$ to at most $4.5\%$. With smoothing, Gaffke
and the product give similar rejection rates.

\begin{table}[!htbp]
\centering
\small
\setlength{\tabcolsep}{4pt}
\begin{tabular}{@{}lrrrrrr@{}}
\toprule
 & \multicolumn{3}{c}{$N=50$} & \multicolumn{3}{c}{$N=80$} \\
\cmidrule(lr){2-4}\cmidrule(lr){5-7}
Method & Rejected & Open & Rejected or open & Rejected & Open & Rejected or open \\
\midrule
Gaffke UI & 66.1 & 1.1 & 67.2 & 96.9 & 0.0 & 96.9 \\
Smoothed Gaffke UI  &  0.0 &  0.0 &  0.0 &  3.3 & 1.2 &  4.5 \\
Smoothed split UI   &  0.0 &  0.0 &  0.0 &  3.1 & 1.1 &  4.2 \\
Smoothed SSUI       &  0.0 &  0.0 &  0.0 &  0.2 & 1.4 &  1.6 \\
\bottomrule
\end{tabular}
\caption{Rejections and open decisions (\%) at level $5\%$ for the
equally weighted three-component mixture with separation $s=1.5$,
with 1,000 datasets at each sample size. For each $N$, the first
and third numerical columns give lower and upper bounds on the
rejection rate on these datasets.}
\label{tab:merger-comparison}
\end{table}

For the smoothed tests we also bound the integrals defining $e_b$. For a fixed Gaussian
mixture $f$, write $g(z)=\log f_b(x+bz)$. Each convolved component
has variance at least $b^2$, so the log of each component
plus $z^2/2$ is convex. Taking log-sum-exp shows that $g(z)+z^2/2$
is convex as well. On each interval of a partition of $[-8,8]$,
conditional Jensen's inequality and the chord of this convex
function bound its Gaussian integral from below and above.
Subtracting the integral of $z^2/2$ gives bounds for $g$.
We bound the two tails separately and allow for rounding error.
For smoothed SSUI we average bounds on the uncapped split e-values
before taking the reciprocal.

\subsection{Testing log-concavity}\label[appendix]{app:shape-verification}

We start from the log-concave maximum likelihood estimate on the
holdout. The split test gives an upper bound on $\pG$ and evaluating
Gaffke's merger at this estimate gives a lower bound. If these leave
the decision open, we compute the weights of \Cref{app:recursion}
and fit a weighted log-concave density. We average the current and
new log heights with equal weights and normalize the resulting tent.
We check the bounds at up to 16 iterates and use sequential quadratic
programming if the decision remains open.

We check the proposed heights independently of the optimizer.
Interval arithmetic with outward rounding encloses the kernel
estimate, the tent mass, the merger and the derivatives used in
the upper bound of \Cref{app:shape-implementation}. A normalized
feasible tent gives the lower bound. When the interval still
straddles $0.05$, we repeat the calculation in higher precision
and intersect the two intervals. For the remaining cases at
bandwidth $0.10$, we restart the optimizer from constant log heights
and check the resulting tent with the positive recursion of
\Cref{app:recursion}. No decision remained open for
the three tests in \Cref{fig:logconcave-power,fig:bandwidth}.

The timings in \Cref{fig:logconcave-power} include fitting,
verification and any repeated calculations on an Apple M4 Max.
They exclude generation of the data and splits. For subsampled
universal inference we stop as soon as the accumulated lower
bounds on the split e-values sum to at least $100/\alpha$.
The denominator of the average remains 100.

We estimate the standard error of a difference in power by dividing
the sample standard deviation of the paired differences in rejection
indicators by the square root of the number of datasets. Gaffke's
rejection rate exceeded that of subsampled universal inference by
$0.20$ percentage points at $\delta=5$ and fell short by $0.70$ points
at $\delta=5.2$. The paired standard error was $1.03$ points in both cases.

\begin{figure}[!htbp]
\centering
\includegraphics[width=\linewidth]{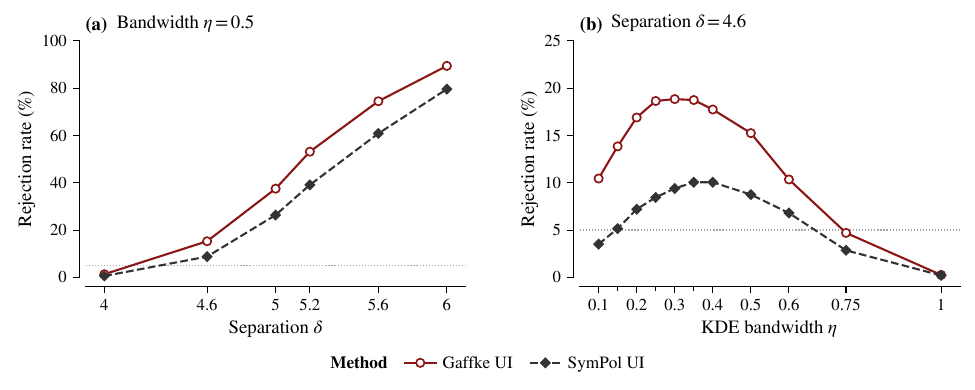}
\caption{Tests of log-concavity at level 5\% (dotted line) on samples
of 100 observations from $\tfrac12 N(-\delta/2,1)+\tfrac12 N(\delta/2,1)$.
Gaffke and SymPol universal inference (UI) share the half-split and
Gaussian kernel estimate of bandwidth $\eta$. Panel (a) uses 2,000 datasets
per separation and (b) the same 2,000 at $\delta=4.6$ for each bandwidth.
The vertical scales differ.}
\label{fig:shape-sympol}
\end{figure}

\begin{samepage}
\emph{Comparison with SymPol.}
We use the finite-dimensional convex program of
\Cref{app:sympol-computation} to bound $\pSP$.
Gaffke rejects more often than SymPol at all six separations
in \Cref{fig:shape-sympol}(a). At $\delta=5.2$, the gain is 14.05
percentage points (53.15\% against 39.10\%, paired standard error
0.78 points). At $\delta=4.6$ and bandwidth $0.2$, Gaffke rejects
on 16.9\% of the datasets and SymPol on 7.2\%
(\Cref{fig:shape-sympol}(b)). No decision remained open.

\end{samepage}

\end{document}